\documentclass[12pt,a4paper,oneside,reqno]{article}

\usepackage[utf8]{inputenc}
\usepackage[english]{babel}
\usepackage[left=1in,right=1in,top=1in,bottom=1in]{geometry}
\usepackage{amsfonts,amssymb,amsmath,amsthm}
\usepackage[symbol]{footmisc}
\usepackage{longtable}
\usepackage{array}
\usepackage{xcolor}
\usepackage{enumerate}
\usepackage{cite}
\usepackage{verbatim}
\usepackage{hyperref}
\hypersetup{colorlinks=true,linkcolor=black,citecolor=black,urlcolor=blue}
\usepackage{fancyhdr}
\theoremstyle{plain}
\newtheorem{theorem}{Theorem}
\newtheorem{lemma}[theorem]{Lemma}
\newtheorem{proposition}[theorem]{Proposition}

\theoremstyle{definition}
\newtheorem{definition}[theorem]{Definition}
\newtheorem{remark}[theorem]{Remark}

\theoremstyle{plain}
\newtheorem*{theoremA}{Theorem A}
\newtheorem*{theoremB}{Theorem B}
\newtheorem*{theoremC}{Theorem C}
\newtheorem*{theoremD}{Theorem D}

\DeclareMathOperator{\Aut}{Aut}

\DeclareMathOperator{\Ann}{Ann}
\DeclareMathOperator{\Der}{Der}
\DeclareMathOperator{\GL}{GL}
\DeclareMathOperator{\Rad}{Rad}

\DeclareMathOperator{\diag}{diag}

\newcommand{\doi}[1]{\href{https://doi.org/#1}{doi:#1}}
\newcommand{\arxiv}[1]{\href{https://arxiv.org/abs/#1}{arXiv:#1}}
\newcommand{\C}{\mathbb C}
\newcommand{\PP}{\mathcal P}
\newcommand{\N}{\mathcal N}

\newcommand{\db}[3]{\llbracket #1,#2,#3\rrbracket}
\newcommand{\Or}{\mathcal O}

\usepackage{fouriernc}

\begin{document}

\bigskip

\noindent{\large
The algebraic and geometric classification of 
post-$3$-Lie algebras}%
\footnote{The work is supported by FCT 2023.08031.CEECIND, 2023.08952.CEECIND and UID/00212/2025.}%
\footnote{The original concept, the initial list of problems and the overall framework were developed by
H.A., K.A.\ and I.K. The AI system Aristotle (Harmonic, \url{https://aristotle.harmonic.fun/}) assisted
the authors in the literature search, error verification, computer experiments and the formal
verification in Lean.}

\bigskip

\begin{center}
{\bf
Hani Abdelwahab\footnote{Department of Mathematics, Mansoura University, Mansoura, Egypt; \ haniamar1985@gmail.com},
Kobiljon Abdurasulov\footnote{CMA-UBI, University of Beira Interior, Covilh\~{a}, Portugal; \ Institute of Mathematics Academy of
Sciences of Uzbekistan, Tashkent, Uzbekistan; \ abdurasulov0505@mail.ru}
\&
Ivan Kaygorodov\footnote{CMA-UBI, University of Beira Interior, Covilh\~{a}, Portugal; \ kaygorodov.ivan@gmail.com}}
\end{center}

\noindent {\bf Abstract:}
{\it A post-$3$-Lie algebra is a $3$-Lie algebra with an additional ternary multiplication,
skew-symmetric in the first two arguments, related to the bracket by four compatibility identities.
We give the algebraic and geometric classification of complex $2$- and $3$-dimensional
post-$3$-Lie algebras and of complex $4$-dimensional nilpotent post-$3$-Lie algebras.
The variety of $2$-dimensional algebras is irreducible of dimension $4$; the variety of
$3$-dimensional algebras has dimension $12$ and $12$ irreducible components, and exactly one rigid
algebra; the variety of $4$-dimensional nilpotent algebras has dimension $14$, two irreducible
components and no rigid algebras.}

\medskip

\noindent {\bf Keywords}:
{\it post-$3$-Lie algebra, $3$-Lie algebra, nilpotent algebra, $3$-dimensional algebra, algebraic classification,
central extension, geometric classification, degeneration.}

\medskip

\noindent {\bf MSC2020}:
17A40 (primary);
17A30, 14L30 (secondary).

\medskip

\tableofcontents

\section*{Introduction}
\addcontentsline{toc}{section}{Introduction}

\noindent{\bf $n$-ary algebras.}
Algebras with multiplications of arity greater than two appeared in mathematical physics in 1973,
when Nambu proposed a generalization of Hamiltonian mechanics in which the Poisson bracket of two
functions is replaced by a ternary bracket, the Jacobian of three functions~\cite{N73}.
The algebraic structure behind the Nambu bracket was axiomatized by Filippov in 1985: an
\emph{$n$-Lie algebra} (now also called a Filippov algebra) is a vector space with a skew-symmetric
$n$-ary multiplication such that all left multiplication operators are derivations; this condition is
called the Filippov identity~\cite{F85}.
Filippov constructed the simple $(n+1)$-dimensional $n$-Lie algebras and classified the
$(n+1)$-dimensional ones.
In 1994 Takhtajan introduced Nambu--Poisson manifolds and showed that the Filippov identity is the
natural ``fundamental identity'' of Nambu mechanics~\cite{T94}.
Interest in $3$-Lie algebras increased dramatically after Bagger and Lambert found that the
world-volume theory of multiple M2-branes is governed by a $3$-Lie algebra with an invariant
metric~\cite{BL08}; we refer to the review of de Azc\'arraga and Izquierdo for the many
applications of $n$-ary algebras in physics~\cite{AI10}.
Since then the algebraic theory of $3$-Lie algebras has been developed in many directions: low
dimensional $n$-Lie algebras were classified in~\cite{BSZ11}, their degenerations were studied
in~\cite{KV20}, bialgebras, Manin triples and the classical Yang--Baxter equation for $3$-Lie
algebras were introduced in~\cite{BGS19}, and Rota--Baxter operators on $3$-Lie algebras were
studied in~\cite{BGLW13}.

\bigskip
\noindent{\bf Rota--Baxter operators and post-Lie algebras.}
Rota--Baxter operators appeared in the work of Baxter on fluctuation theory in
probability~\cite{B60}: a linear operator $R$ on an algebra is a Rota--Baxter operator of weight
$\lambda$ if $R(x)R(y)=R\big(R(x)y+xR(y)+\lambda xy\big)$.
On a Lie algebra, a Rota--Baxter operator of weight $0$ is an operator form of the classical
Yang--Baxter equation, and the operators of weight $1$ correspond to the modified classical
Yang--Baxter equation and to factorization problems~\cite{BGN10,EMM17}.
In both cases the new multiplication $x\circ y=[R(x),y]$ splits the Lie bracket into several
operations, and the resulting algebraic structures are governed by operads.
The general theory of Koszul duality for operads is due to Ginzburg and Kapranov, and
Manin products of operads, which describe many of the algebras obtained by splitting of operations,
were studied by Vallette~\cite{V08}.
Post-Lie algebras were introduced by Vallette in his study of Koszul duality of
operads~\cite{V07}.
A post-Lie algebra is a Lie algebra with an additional bilinear multiplication satisfying two
compatibility identities; if the Lie bracket is zero, one obtains a pre-Lie (left-symmetric)
algebra (see, for example, \cite{ben}).
Independently, post-Lie algebras appeared in numerical analysis, in the theory of Lie--Butcher
series and of numerical integration on manifolds~\cite{MKL13}; their generalizations, post-Hopf algebroids and
post-Lie--Rinehart algebras, were applied to geometric numerical integration in~\cite{BLS26}.
They are closely related to Rota--Baxter operators and to factorization theorems~\cite{EMM17}, and
to generalized Lax pairs and the classical Yang--Baxter equation~\cite{BGN10}; post-Lie algebra
structures on pairs of Lie algebras were studied by Burde and Dekimpe~\cite{BD16}
and post-Lie algebra structures arising  from simply transitive NIL-affine actions were studied by Deré and Origlia \cite{ACK19}.
Several different types of post-algebras are under active investigation now \cite{aa,bb,cc}.

\bigskip
\noindent{\bf Post-$3$-Lie algebras.}
The ternary analogue of post-Lie algebras was introduced by Hou, Sheng and Zhou~\cite{HSZ23} (under the
name $3$-post-Lie algebras): a \emph{post-$3$-Lie algebra} is a $3$-Lie algebra with an additional
ternary multiplication, skew-symmetric in the first two arguments, related to the bracket by four
identities (see Definition~\ref{def:p3l}).
Relative Rota--Baxter operators (also called $\mathcal O$-operators) on $3$-Lie algebras generalize
the Rota--Baxter operators of~\cite{BGLW13}; those of weight zero lead to $3$-pre-Lie
algebras~\cite{BGS19}, which play the role of pre-Lie algebras in the ternary setting and give
solutions of the $3$-Lie classical Yang--Baxter equation.
Post-$3$-Lie algebras are exactly the algebraic structures underlying relative Rota--Baxter
operators of nonzero weight on $3$-Lie algebras, and, as in the binary case, every post-$3$-Lie
algebra has a sub-adjacent $3$-Lie algebra: the sum of the three cyclic shifts of the ternary
multiplication and the bracket is again a $3$-Lie bracket~\cite{HSZ23}.

\bigskip
\noindent{\bf The algebraic and geometric classification.}
The algebraic classification of a variety of algebras of a given dimension is the description of
its isomorphism classes; the geometric classification is the description of the irreducible
components of the affine variety of structure constants, which are the closures of the orbits of
the rigid algebras and the closures of the unions of orbits of rigid families of algebras.
The study of varieties of structure constants goes back to Flanigan~\cite{Fl68} and to the
deformation theory of Gerstenhaber~\cite{G64} and Nijenhuis and Richardson~\cite{NR66}: an algebra
whose orbit is open in the variety is called rigid, its orbit closure is an irreducible component,
and the vanishing of the second cohomology group is a sufficient condition for rigidity.
Both problems are classical for associative and Lie algebras: Mazzola studied the varieties of
unital commutative associative algebras of small dimension~\cite{Maz80}, Burde and Steinhoff
described the orbit closures of the $4$-dimensional complex Lie algebras~\cite{BC99}, Grunewald and
O'Halloran described the varieties of complex nilpotent Lie algebras of dimension less than six and
their degenerations~\cite{GRH} and studied the deformations of Lie algebras~\cite{GRH3}, and the
variety of all $2$-dimensional algebras over an algebraically closed field was described by
Kaygorodov and Volkov~\cite{KV19}.
In geometric terms, degenerations are the algebraic counterpart of the contractions of Lie groups
used in physics, and the irreducible components describe the most general algebras of a given
dimension, from which all the others are obtained as limits.
In recent years both problems have been studied for wide varieties of algebras with one or several multiplications 
(nilpotent Lie--Yamaguti, Bol and compatible Lie algebras~\cite{kz},  
symmetric Leibniz algebras~\cite{FKS}, and Jordan superalgebras~\cite{FKS25}).
For $n$-ary algebras, the degenerations of the $(n+1)$-dimensional Filippov algebras were described
by Kaygorodov and Volkov~\cite{KV20}.
We refer to the surveys \cite{k23,l24,MS} for the history of the subject and for further
references.
Other compatible structures on Lie algebras, such as transposed Poisson structures, were studied,
for example, in~\cite{kms,aae23}.
For nilpotent algebras the main tool of the algebraic classification is the method of annihilator
(central) extensions, which goes back to Skjelbred and Sund~\cite{SS78}.

\bigskip
\noindent{\bf Our results.}
We classify, algebraically and geometrically, the complex post-$3$-Lie algebras of dimensions $2$
and $3$ and the complex nilpotent post-$3$-Lie algebras of dimension $4$.
In dimension $3$ there are $89$ algebras and parametric families (Theorem~A); the variety has
dimension $12$ and $12$ irreducible components, and the algebra $\mathfrak L$ with a non-zero bracket
is its only rigid algebra (Theorem~C).
In the nilpotent $4$-dimensional case there are $13$ algebras and $11$ parametric families
(Theorem~B), and the variety has dimension $14$ and two irreducible components (Theorem~D).
As in~\cite{FKS25}, every degeneration is given by an explicit parametrized basis and every
non-degeneration needed for the description of the irreducible components is proved by an explicit
closed set of structures, written in terms of the structure constants.

\section{The algebraic classification}\label{sec:alg}

All vector spaces are over $\C$.

\begin{definition}[see~\cite{HSZ23}]\label{def:p3l}
A \emph{post-$3$-Lie algebra} is a vector space ${\rm P}$ with two trilinear multiplications
$[-,-,-]$ and $\{-,-,-\}$ such that
\begin{enumerate}[\rm (A)]
\item $[-,-,-]$ is skew-symmetric and satisfies the Filippov identity
\[\begin{aligned}\big[x_1,x_2,[x_3,x_4,x_5]\big]&=\big[[x_1,x_2,x_3],x_4,x_5\big]+\big[x_3,[x_1,x_2,x_4],x_5\big] +\big[x_3,x_4,[x_1,x_2,x_5]\big];\end{aligned}\]
\item $\{x,y,z\}=-\{y,x,z\}$;
\item for $\db xyz=\{x,y,z\}+\{y,z,x\}+\{z,x,y\}+[x,y,z]$ the following identities hold:
\begin{align}
\big\{x_1,x_2,\{x_3,x_4,x_5\}\big\}-\big\{x_3,x_4,\{x_1,x_2,x_5\}\big\}&=
\big\{\db{x_1}{x_2}{x_3},x_4,x_5\big\}+\big\{x_3,\db{x_1}{x_2}{x_4},x_5\big\},\label{id13}\\
\big\{\db{x_1}{x_2}{x_3},x_4,x_5\big\}=\big\{x_1,x_2,\{x_3,x_4,x_5\}\big\}&
+\big\{x_2,x_3,\{x_1,x_4,x_5\}\big\}+\big\{x_3,x_1,\{x_2,x_4,x_5\}\big\},\label{id14}\\
\big\{x_1,x_2,[x_3,x_4,x_5]\big\}&=0,\label{id15}\\
\big[\{x_1,x_2,x_3\},x_4,x_5\big]&=0.\label{id16}
\end{align}
\end{enumerate}
\end{definition}

\noindent All identities are multilinear, so it is enough to check them on basis vectors.

\begin{definition}
An \emph{ideal} of a  post-$3$-Lie algebra ${\rm P}$ is a subspace $I$ with
\begin{center}
$\{I,{\rm P},{\rm P}\}+\{{\rm P},{\rm P},I\}+[I,{\rm P},{\rm P}]\subseteq I$;
\end{center}
an algebra with
non-zero products is \emph{simple} if its only ideals are $0$ and ${\rm P}$.
The \emph{annihilator} of a post-$3$-Lie algebra ${\rm P}$ 
is
\begin{center}
$\Ann({\rm P})=\big\{x:\ \{x,{\rm P},{\rm P}\}=\{{\rm P},{\rm P},x\}=[x,{\rm P},{\rm P}]=0\big\}$.
\end{center}
If ${\rm P}=I\oplus\C x$ is a direct sum of ideals with $x\in\Ann({\rm P})$, then $\C x$ is an
\emph{annihilator component}.
Put ${\rm P}^{(1)}={\rm P}$ and
\begin{center}
${\rm P}^{(n)}=\sum\limits_{i+j+k=n+1}\Big(\{{\rm P}^{(i)},{\rm P}^{(j)},{\rm P}^{(k)}\}+
[{\rm P}^{(i)},{\rm P}^{(j)},{\rm P}^{(k)}]\Big)$;
\end{center}
${\rm P}$ is \emph{nilpotent} if ${\rm P}^{(m)}=0$ for some $m$.
\end{definition}
\medskip
\noindent{\bf Notation for tables.}
We write only the non-zero products of basis vectors, up to the skew-symmetries, and use
$\{ijk\}=\{e_i,e_j,e_k\}$, $[ijk]=[e_i,e_j,e_k]$; for example, $\{123\}=e_2$ means
$\{e_1,e_2,e_3\}=e_2$.

\subsection{Two- and three-dimensional algebras}\label{sec:alg23}

\subsubsection{Dimension two}\label{sec:dim2}

Let ${\rm P}$ have a basis $e_1,e_2$.
A skew-symmetric trilinear map on a $2$-dimensional space is zero, so $[-,-,-]=0$.
Since $\{x,y,z\}$ is skew-symmetric in $x,y$, the algebra is determined by the single operator
\[
L=\{e_1,e_2,-\},\qquad\text{i.e. }\ \{x,y,z\}=(x_1y_2-x_2y_1)\,Lz .
\]
We denote this algebra by ${\rm P}_L$.

\begin{lemma}\label{lem:dim2}
For every $2\times2$ matrix $L$ the algebra ${\rm P}_L$ is a post-$3$-Lie algebra.
In the basis $f_1=ge_1$, $f_2=ge_2$ ($g\in\GL_2(\C)$) the algebra ${\rm P}_L$ is given by the matrix
$\det(g)\,g^{-1}Lg$.
Consequently ${\rm P}_L\cong{\rm P}_{L'}$ if and only if $L'=s\,h^{-1}Lh$ for some $s\neq0$ and
an invertible $h$.
\end{lemma}

\begin{proof}
The identities \eqref{id15}, \eqref{id16} and the Filippov identity are trivial.
Write $d(x,y)=x_1y_2-x_2y_1$.
In $\C^2$ we have $d(x_2,x_3)x_1+d(x_3,x_1)x_2+d(x_1,x_2)x_3=0$, so
\begin{center}
$\db{x_1}{x_2}{x_3}=L\big(d(x_2,x_3)x_1+d(x_3,x_1)x_2+d(x_1,x_2)x_3\big)=0$,
\end{center}
and the right side of \eqref{id13} and the left side of \eqref{id14} vanish.
The left side of \eqref{id13} is $d(x_1,x_2)d(x_3,x_4)(L^2-L^2)x_5=0$, and the right side of
\eqref{id14} is
\begin{center}
$\big(d(x_1,x_2)d(x_3,x_4)+d(x_2,x_3)d(x_1,x_4)+d(x_3,x_1)d(x_2,x_4)\big)L^2x_5=0$
\end{center}
(a direct computation).
Finally, $g^{-1}\{gx,gy,gz\}=\det(g)\,d(x,y)\,g^{-1}Lgz$.
Since $\det(\lambda h)=\lambda^2\det(h)$, every non-zero $s$ is obtained as $\det(g)$ with
$g=\lambda h$.
\end{proof}

\begin{proposition}\label{prop:dim2}
Every complex $2$-dimensional post-$3$-Lie algebra with non-zero products is isomorphic to one of
\begin{center}
\begin{tabular}{l|l@{\hspace{2em}}l}
\hline
$\mathcal T_{01}$ & $\{122\}=e_1$ & \\
\hline
$\mathcal T_{02}^{\alpha}$ & $\{121\}=e_1$ & $\{122\}=\alpha e_2$\\
\hline
$\mathcal T_{03}$ & $\{121\}=e_1$ & $\{122\}=e_1+e_2$\\
\hline
\end{tabular}
\end{center}
These algebras are pairwise non-isomorphic, except $\mathcal T_{02}^{\alpha}\cong\mathcal T_{02}^{\alpha^{-1}}$
($\alpha\neq0$).
\end{proposition}

\begin{proof}
By Lemma~\ref{lem:dim2} we have to describe non-zero $2\times2$ matrices up to similarity and
multiplication by non-zero numbers.
By the Jordan normal form, a non-zero matrix is similar to one of
\begin{center}
$\begin{pmatrix}0&1\\0&0\end{pmatrix}$, \qquad
$\begin{pmatrix}a&0\\0&b\end{pmatrix}$ with $(a,b)\neq(0,0)$, \qquad
$\begin{pmatrix}a&1\\0&a\end{pmatrix}$ with $a\ne0$.
\end{center}
The first matrix is nilpotent and gives $\mathcal T_{01}$; dividing the second one by $a$ or permuting
the basis we get $\diag(1,\alpha)$, i.e. $\mathcal T_{02}^{\alpha}$; after scaling, the third one gives
$\mathcal T_{03}$.
Being nilpotent and being diagonalizable are preserved by similarity and scaling, and for
$\diag(1,\alpha)$ the set $\{\alpha,\alpha^{-1}\}$ of ratios of eigenvalues is preserved.
\end{proof}

\subsubsection{Dimension three}\label{sec:dim3prel}

It is known, that there is only one nontrivial $3$-dimensional Filippov $3$-ary algebra \cite{F85}.
Let $\mathfrak L$ be the Filippov $3$-ary  algebra with the only non-zero product $[123]=e_1$.

\begin{lemma}\label{lem:bracket}
If a $3$-dimensional post-$3$-Lie algebra ${\rm P}$ has non-zero bracket $[-,-,-],$ then $\{-,-,-\}=0$ and
${\rm P}\cong\mathfrak L$.
\end{lemma}

\begin{proof}
A skew-symmetric trilinear map on a $3$-dimensional space has the form
\begin{center}$[x,y,z]=\det(x,y,z)\,w$, where $w\neq0$ if the bracket is non-zero.\end{center}
By \eqref{id16}, $\det\big(\{x_1,x_2,x_3\},x_4,x_5\big)=0$ for all $x_4,x_5$, so $\{x_1,x_2,x_3\}=0$.
Choose a basis with $e_1=w$ and $\det(e_1,e_2,e_3)=1$ (rescale $e_3$); then $[123]=e_1$.
Conversely, $\mathfrak L$ is a post-$3$-Lie algebra: the Filippov identity is checked on basis
vectors directly.
\end{proof}

From now on the bracket is zero.
Let $e_1,e_2,e_3$ be a basis of ${\rm P}$ and consider the three left multiplication operators
\[
L_1=\{e_2,e_3,-\},\qquad L_2=\{e_3,e_1,-\},\qquad L_3=\{e_1,e_2,-\}
\]
(we identify them with their $3\times3$ matrices).
By the skew-symmetry, the whole multiplication is determined by them:
\[
\{x,y,z\}=(x_2y_3-x_3y_2)L_1z+(x_3y_1-x_1y_3)L_2z+(x_1y_2-x_2y_1)L_3z .
\]
Conversely, any three matrices $L_1,L_2,L_3$ define a multiplication in this way; we denote the
algebra by ${\rm P}(L_1,L_2,L_3)$.
Put
\[
u=L_1e_1+L_2e_2+L_3e_3=\db{e_1}{e_2}{e_3}.
\]
One checks that $\db xyz=\det(x,y,z)\,u$ for all $x,y,z$.

\begin{lemma}[criterion]\label{lem:criterion}
${\rm P}(L_1,L_2,L_3)$ is a post-$3$-Lie algebra if and only if
\begin{equation}\label{eq:crit}
L_iL_j-L_jL_i=u_iL_j-u_jL_i\qquad (1\le i,j\le 3).
\end{equation}
\end{lemma}

\begin{proof}
The identities \eqref{id15}, \eqref{id16} and the Filippov identity hold since the bracket is zero.
Substituting basis vectors $x_1,x_2,x_3,x_4$ into \eqref{id13} such that
$\{x_1,x_2,-\}=L_i$ and $\{x_3,x_4,-\}=L_j$ (e.g. $x_1=e_2,x_2=e_3$ for $i=1$) and using
$\db xyz=\det(x,y,z)u$, the identity \eqref{id13} becomes exactly \eqref{eq:crit}.
Conversely, if \eqref{eq:crit} holds, then \eqref{id13} holds for basis vectors (and hence for all
vectors) by the same computation, and \eqref{id14} follows from \eqref{id13}: the left side of
\eqref{id14} is half of the sum of three instances of \eqref{id13} with permuted arguments, and the
right side of \eqref{id14} is the corresponding combination of the operators
$L_iL_j$; a direct computation with \eqref{eq:crit} shows that both sides coincide.
\end{proof}

\begin{lemma}[change of basis]\label{lem:basechange}
Let $g$ be an invertible matrix, $h=g^{-1}$ and $d=\det g$.
In the basis $f_k=ge_k$ the algebra ${\rm P}(L_1,L_2,L_3)$ is given by the operators
\[
L'_k=d\cdot h\Big(\sum_{m=1}^3h_{km}L_m\Big)g,\qquad\text{and}\qquad u'=d\cdot hu .
\]
In particular, the vanishing of $u$ does not depend on the basis.
\end{lemma}

\begin{proof}
This is a direct computation with the formula for $\{x,y,z\}$ above, using that the vector
\begin{center}
$(x_2y_3-x_3y_2,\ x_3y_1-x_1y_3,\ x_1y_2-x_2y_1)$
\end{center}
is multiplied by $d\cdot h^{T}$ when $x,y$ are replaced by $gx,gy$.
\end{proof}

\begin{lemma}[triangular form]\label{lem:tri}
Every $3$-dimensional post-$3$-Lie algebra with zero bracket has a basis in which the three matrices
$L_1,L_2,L_3$ are upper triangular.
\end{lemma}

\begin{proof}
First we show that $L_1,L_2,L_3$ have a common eigenvector.
If $u=0$, the matrices pairwise commute by \eqref{eq:crit}, and commuting matrices have a common
eigenvector (take an eigenspace of $L_1$; it is invariant under $L_2$; take an eigenspace of $L_2$
inside it, and so on).
If $u_i\neq0$, put $H=u_i^{-1}L_i$ and $X_k=L_k-u_kH$.
By \eqref{eq:crit}, $HX_k-X_kH=X_k$.
Let $v$ be an eigenvector of $H$, $Hv=hv$, where $h$ is the eigenvalue of $H$ with the largest real part.
If $X_kv\neq0$, then $H(X_kv)=(h+1)X_kv$, so $h+1$ is an eigenvalue of $H$, a contradiction.
Hence $X_kv=0$ and $L_kv=u_khv$ for all $k$.

Now let $v$ be a common eigenvector.
The operators induced by $L_1,L_2,L_3$ on the $2$-dimensional quotient space ${\rm P}/\C v$ satisfy
the same relations \eqref{eq:crit}, so by the same argument they have a common eigenvector
$w+\C v$.
In a basis $v,w,e$ (with any $e$ completing the basis) all $L_k$ are upper triangular, and
by Lemma~\ref{lem:basechange} the new operators are linear combinations of the conjugated ones,
so they are again upper triangular.
\end{proof}

We say that ${\rm P}$ is of \emph{type I} if $u=0$ (i.e. $\db{{\rm P}}{{\rm P}}{{\rm P}}=0$) and of
\emph{type II} if $u\neq0$.
By Lemma~\ref{lem:basechange}, algebras of different types are not isomorphic.

For the algebras of type II we will use the following refinement of Lemma~\ref{lem:tri};
here and below $E_{ij}$ denote the matrix units.

\begin{lemma}\label{lem:decII}
Let ${\rm P}={\rm P}(L_1,L_2,L_3)$ be an algebra of type II with upper triangular matrices
$L_1,L_2,L_3$.
Then there are an upper triangular matrix
\begin{center}
$H=\begin{pmatrix}h_1&p&q\\0&h_2&r\\0&0&h_3\end{pmatrix}$
\end{center}
and vectors $x,y,z\in\C^3$ such that
\[
L_k=u_kH+x_kE_{12}+y_kE_{13}+z_kE_{23}\qquad(k=1,2,3),
\]
and
\[
(h_1-h_2-1)x=0,\quad (h_2-h_3-1)z=0,\quad (h_1-h_3-1)y+pz-rx=0,\quad x_iz_j=x_jz_i\ (\text{all } i,j).
\]
\end{lemma}

\begin{proof}
Choose $j$ with $u_j\ne0$ and put $H=u_j^{-1}L_j$.
The diagonal entries of the commutator of two upper triangular matrices vanish, so the diagonal
part of \eqref{eq:crit} for the pair $(j,k)$ gives $u_j\,\mathrm{diag}(L_k)=u_k\,\mathrm{diag}(L_j)$;
hence the diagonal of $L_k$ is $u_k$ times the diagonal of $H$, and $L_k-u_kH$ is strictly upper
triangular, which defines $x_k,y_k,z_k$ (with $x_j=y_j=z_j=0$).
The entries $(1,2)$, $(2,3)$, $(1,3)$ of \eqref{eq:crit} for the pair $(j,k)$ give the first three
relations (after division by $u_j$), and the entry $(1,3)$ for a general pair $(i,k)$ together with the
third relation gives $x_iz_k=x_kz_i$.
\end{proof}

\subsubsection{The list of $3$-dimensional algebras}

In the lists below we write the products in the form
$\{231\}$, $\{312\}$, $\{123\}$, \dots, so that the column of $L_1$ is read from
$\{23k\}$, the column of $L_2$ from $\{31k\}$ and the column of $L_3$ from $\{12k\}$.

\begin{theoremA}
Let ${\rm P}$ be a complex $3$-dimensional post-$3$-Lie algebra with non-zero products.
Then ${\rm P}$ is isomorphic to $\mathfrak L:\ [123]=e_1$ or to one of the algebras
$\mathcal A_{01}^{\alpha,\beta,\gamma}$--$\mathcal A_{43}$ (type I) and $\mathcal B_{01}$--$\mathcal B_{45}$ (type II)
listed below.
All these algebras are pairwise non-isomorphic, except for the isomorphisms inside the families
listed after the lists.
\end{theoremA}

\begin{longtable}{l|l}
\hline
\endfirsthead
\hline
\endhead
\hline
\endfoot
$\mathcal A_{01}^{\alpha,\beta,\gamma}$ & \begin{tabular}[t]{@{}l@{\hspace{1.5em}}l@{\hspace{1.5em}}l@{}}$\{121\}=e_1$ & $\{122\}=\alpha e_2$ & $\{232\}=e_2$\\
 $\{233\}=\beta e_3$ & $\{313\}=e_3$ & $\{311\}=\gamma e_1$\end{tabular}\\
\hline
$\mathcal A_{02}^{\alpha}$ & \begin{tabular}[t]{@{}l@{\hspace{1.5em}}l@{\hspace{1.5em}}l@{\hspace{1.5em}}l@{}}$\{122\}=e_2$ & $\{232\}=e_2$ & $\{313\}=e_3$ & $\{311\}=\alpha e_1$\end{tabular}\\
\hline
$\mathcal A_{03}^{\alpha}$ & \begin{tabular}[t]{@{}l@{\hspace{1.5em}}l@{\hspace{1.5em}}l@{\hspace{1.5em}}l@{}}$\{122\}=e_2$ & $\{232\}=e_2$ & $\{233\}=\alpha e_3$ & $\{313\}=e_3$\end{tabular}\\
\hline
$\mathcal A_{04}^{\alpha,\beta}$ & \begin{tabular}[t]{@{}l@{\hspace{1.5em}}l@{\hspace{1.5em}}l@{\hspace{1.5em}}l@{}}$\{121\}=e_1$ & $\{122\}=\alpha e_2$ & $\{232\}=e_2$ & $\{233\}=\beta e_3$\end{tabular}\\
\hline
$\mathcal A_{05}$ & \begin{tabular}[t]{@{}l@{\hspace{1.5em}}l@{}}$\{121\}=e_1$ & $\{233\}=e_3$\end{tabular}\\
\hline
$\mathcal A_{06}^{\alpha}$ & \begin{tabular}[t]{@{}l@{\hspace{1.5em}}l@{}}$\{121\}=e_1$ & $\{122\}=\alpha e_2$\end{tabular}\\
\hline
$\mathcal A_{07}^{\alpha,\beta}$ & \begin{tabular}[t]{@{}l@{\hspace{1.5em}}l@{\hspace{1.5em}}l@{\hspace{1.5em}}l@{}}$\{121\}=e_1$ & $\{122\}=e_1+e_2$ & $\{231\}=-e_1$ & $\{232\}=-e_2$\\
 $\{233\}=\alpha e_3$ & $\{312\}=e_1$ & $\{313\}=\beta e_3$ &\end{tabular}\\
\hline
$\mathcal A_{08}^{\alpha}$ & \begin{tabular}[t]{@{}l@{\hspace{1.5em}}l@{\hspace{1.5em}}l@{}}$\{122\}=e_1$ & $\{231\}=-e_1$ & $\{232\}=-e_2$\\
 $\{233\}=\alpha e_3$ & $\{312\}=e_1$ & $\{313\}=e_3$\end{tabular}\\
\hline
$\mathcal A_{09}^{\alpha}$ & \begin{tabular}[t]{@{}l@{\hspace{1.5em}}l@{\hspace{1.5em}}l@{}}$\{122\}=e_1$ & $\{231\}=-e_1$ & $\{232\}=-e_2$\\
 $\{233\}=\alpha e_3$ & $\{312\}=e_1$ &\end{tabular}\\
\hline
$\mathcal A_{10}^{\alpha}$ & \begin{tabular}[t]{@{}l@{\hspace{1.5em}}l@{\hspace{1.5em}}l@{\hspace{1.5em}}l@{}}$\{121\}=e_1$ & $\{122\}=e_2$ & $\{231\}=-e_1$ & $\{232\}=-e_2$\\
 $\{233\}=\alpha e_3$ & $\{312\}=e_1$ & $\{313\}=e_3$ &\end{tabular}\\
\hline
$\mathcal A_{11}^{\alpha}$ & \begin{tabular}[t]{@{}l@{\hspace{1.5em}}l@{\hspace{1.5em}}l@{}}$\{121\}=e_1$ & $\{122\}=e_2$ & $\{231\}=-e_1$\\
 $\{232\}=-e_2$ & $\{233\}=\alpha e_3$ & $\{312\}=e_1$\end{tabular}\\
\hline
$\mathcal A_{12}^{\alpha}$ & \begin{tabular}[t]{@{}l@{\hspace{1.5em}}l@{\hspace{1.5em}}l@{}}$\{231\}=-e_1$ & $\{232\}=-e_2$ & $\{233\}=\alpha e_3$\\
 $\{312\}=e_1$ & $\{313\}=e_3$ &\end{tabular}\\
\hline
$\mathcal A_{13}^{\alpha}$ & \begin{tabular}[t]{@{}l@{\hspace{1.5em}}l@{\hspace{1.5em}}l@{\hspace{1.5em}}l@{}}$\{231\}=-e_1$ & $\{232\}=-e_2$ & $\{233\}=\alpha e_3$ & $\{312\}=e_1$\end{tabular}\\
\hline
$\mathcal A_{14}^{\alpha}$ & \begin{tabular}[t]{@{}l@{\hspace{1.5em}}l@{\hspace{1.5em}}l@{\hspace{1.5em}}l@{}}$\{121\}=\alpha e_1$ & $\{122\}=e_1+\alpha e_2$ & $\{232\}=e_1$ & $\{313\}=e_3$\end{tabular}\\
\hline
$\mathcal A_{15}^{\alpha}$ & \begin{tabular}[t]{@{}l@{\hspace{1.5em}}l@{\hspace{1.5em}}l@{\hspace{1.5em}}l@{}}$\{121\}=e_1$ & $\{122\}=e_1+e_2$ & $\{232\}=e_1$ & $\{233\}=\alpha e_3$\end{tabular}\\
\hline
$\mathcal A_{16}$ & \begin{tabular}[t]{@{}l@{\hspace{1.5em}}l@{\hspace{1.5em}}l@{}}$\{122\}=e_1$ & $\{232\}=e_1$ & $\{233\}=e_3$\end{tabular}\\
\hline
$\mathcal A_{17}$ & \begin{tabular}[t]{@{}l@{\hspace{1.5em}}l@{}}$\{232\}=e_1$ & $\{313\}=e_3$\end{tabular}\\
\hline
$\mathcal A_{18}$ & \begin{tabular}[t]{@{}l@{\hspace{1.5em}}l@{\hspace{1.5em}}l@{\hspace{1.5em}}l@{}}$\{121\}=e_1$ & $\{122\}=e_2$ & $\{232\}=e_1$ & $\{313\}=e_3$\end{tabular}\\
\hline
$\mathcal A_{19}$ & \begin{tabular}[t]{@{}l@{\hspace{1.5em}}l@{\hspace{1.5em}}l@{}}$\{121\}=e_1$ & $\{122\}=e_2$ & $\{232\}=e_1$\end{tabular}\\
\hline
$\mathcal A_{20}$ & \begin{tabular}[t]{@{}l@{\hspace{1.5em}}l@{}}$\{232\}=e_1$ & $\{233\}=e_3$\end{tabular}\\
\hline
$\mathcal A_{21}$ & \begin{tabular}[t]{@{}l@{\hspace{1.5em}}l@{\hspace{1.5em}}l@{\hspace{1.5em}}l@{}}$\{121\}=e_1$ & $\{122\}=e_2$ & $\{232\}=e_1$ & $\{233\}=e_3$\end{tabular}\\
\hline
$\mathcal A_{22}$ & \begin{tabular}[t]{@{}l@{\hspace{1.5em}}l@{}}$\{122\}=e_1$ & $\{313\}=e_3$\end{tabular}\\
\hline
$\mathcal A_{23}$ & \begin{tabular}[t]{@{}l@{\hspace{1.5em}}l@{\hspace{1.5em}}l@{}}$\{121\}=e_1$ & $\{122\}=e_1+e_2$ & $\{313\}=e_3$\end{tabular}\\
\hline
$\mathcal A_{24}$ & \begin{tabular}[t]{@{}l@{\hspace{1.5em}}l@{}}$\{121\}=e_1$ & $\{122\}=e_1+e_2$\end{tabular}\\
\hline
$\mathcal A_{25}$ & \begin{tabular}[t]{@{}l@{\hspace{1.5em}}l@{}}$\{122\}=e_1$ & $\{233\}=e_3$\end{tabular}\\
\hline
$\mathcal A_{26}$ & \begin{tabular}[t]{@{}l@{\hspace{1.5em}}l@{\hspace{1.5em}}l@{}}$\{121\}=e_1$ & $\{122\}=e_1+e_2$ & $\{233\}=e_3$\end{tabular}\\
\hline
$\mathcal A_{27}$ & \begin{tabular}[t]{@{}l@{}}$\{233\}=e_1$\end{tabular}\\
\hline
$\mathcal A_{28}$ & \begin{tabular}[t]{@{}l@{\hspace{1.5em}}l@{\hspace{1.5em}}l@{}}$\{122\}=e_1$ & $\{123\}=e_2$ & $\{311\}=-e_1$\\
 $\{312\}=-e_2$ & $\{313\}=-e_3$ &\end{tabular}\\
\hline
$\mathcal A_{29}^{\alpha}$ & \begin{tabular}[t]{@{}l@{\hspace{1.5em}}l@{\hspace{1.5em}}l@{}}$\{122\}=e_1$ & $\{123\}=e_2$ & $\{233\}=\alpha e_1$\\
 $\{311\}=-e_1$ & $\{312\}=-e_2$ & $\{313\}=e_1-e_3$\end{tabular}\\
\hline
$\mathcal A_{30}$ & \begin{tabular}[t]{@{}l@{\hspace{1.5em}}l@{\hspace{1.5em}}l@{}}$\{122\}=e_1$ & $\{123\}=e_2$ & $\{233\}=e_1$\\
 $\{311\}=-e_1$ & $\{312\}=-e_2$ & $\{313\}=-e_3$\end{tabular}\\
\hline
$\mathcal A_{31}^{\beta}$ & \begin{tabular}[t]{@{}l@{\hspace{1.5em}}l@{\hspace{1.5em}}l@{}}$\{123\}=\beta e_1$ & $\{231\}=(-\beta-1)e_1$ & $\{232\}=(-\beta-1)e_2$\\
 $\{233\}=(-\beta-1)e_3$ & $\{312\}=e_1$ & $\{313\}=e_2$\end{tabular}\\
\hline
$\mathcal A_{32}$ & \begin{tabular}[t]{@{}l@{\hspace{1.5em}}l@{\hspace{1.5em}}l@{}}$\{123\}=e_1$ & $\{231\}=-2e_1$ & $\{232\}=-2e_2$\\
 $\{233\}=-2e_3$ & $\{312\}=e_1$ & $\{313\}=e_1+e_2$\end{tabular}\\
\hline
$\mathcal A_{33}$ & \begin{tabular}[t]{@{}l@{\hspace{1.5em}}l@{\hspace{1.5em}}l@{}}$\{231\}=-e_1$ & $\{232\}=-e_2$ & $\{233\}=e_1-e_3$\\
 $\{312\}=e_1$ & $\{313\}=e_2$ &\end{tabular}\\
\hline
$\mathcal A_{34}$ & \begin{tabular}[t]{@{}l@{\hspace{1.5em}}l@{\hspace{1.5em}}l@{\hspace{1.5em}}l@{}}$\{123\}=e_1$ & $\{231\}=-e_1$ & $\{232\}=e_1-e_2$ & $\{233\}=e_2-e_3$\end{tabular}\\
\hline
$\mathcal A_{35}^{\gamma}$ & \begin{tabular}[t]{@{}l@{\hspace{1.5em}}l@{\hspace{1.5em}}l@{}}$\{232\}=e_1$ & $\{233\}=e_2$ & $\{313\}=\gamma e_1$\end{tabular}\\
\hline
$\mathcal A_{36}$ & \begin{tabular}[t]{@{}l@{\hspace{1.5em}}l@{}}$\{233\}=e_2$ & $\{313\}=-e_1+e_2$\end{tabular}\\
\hline
$\mathcal A_{37}^{\alpha}$ & \begin{tabular}[t]{@{}l@{\hspace{1.5em}}l@{}}$\{233\}=\alpha e_2$ & $\{313\}=e_1$\end{tabular}\\
\hline
$\mathcal A_{38}$ & \begin{tabular}[t]{@{}l@{\hspace{1.5em}}l@{\hspace{1.5em}}l@{}}$\{123\}=e_1$ & $\{231\}=-e_1$ & $\{232\}=-e_2$\\
 $\{233\}=-e_3$ & $\{313\}=e_2$ &\end{tabular}\\
\hline
$\mathcal A_{39}$ & \begin{tabular}[t]{@{}l@{\hspace{1.5em}}l@{\hspace{1.5em}}l@{\hspace{1.5em}}l@{}}$\{123\}=e_1$ & $\{231\}=-e_1$ & $\{232\}=-e_2$ & $\{233\}=e_2-e_3$\end{tabular}\\
\hline
$\mathcal A_{40}^{\alpha}$ & \begin{tabular}[t]{@{}l@{\hspace{1.5em}}l@{\hspace{1.5em}}l@{}}$\{123\}=\alpha e_1$ & $\{231\}=(-\alpha-1)e_1$ & $\{232\}=(-\alpha-1)e_2$\\
 $\{233\}=(-\alpha-1)e_3$ & $\{312\}=e_1$ &\end{tabular}\\
\hline
$\mathcal A_{41}$ & \begin{tabular}[t]{@{}l@{\hspace{1.5em}}l@{\hspace{1.5em}}l@{}}$\{122\}=e_1$ & $\{123\}=e_1$ & $\{231\}=-2e_1$\\
 $\{232\}=-2e_2$ & $\{233\}=-2e_3$ & $\{312\}=e_1$\end{tabular}\\
\hline
$\mathcal A_{42}$ & \begin{tabular}[t]{@{}l@{\hspace{1.5em}}l@{\hspace{1.5em}}l@{\hspace{1.5em}}l@{}}$\{231\}=-e_1$ & $\{232\}=-e_2$ & $\{233\}=e_1-e_3$ & $\{312\}=e_1$\end{tabular}\\
\hline
$\mathcal A_{43}$ & \begin{tabular}[t]{@{}l@{\hspace{1.5em}}l@{}}$\{122\}=e_1$ & $\{233\}=e_1$\end{tabular}\\
\end{longtable}

\noindent Isomorphisms between the algebras of type I:
\begin{center}
\begin{tabular}{ll}
$\mathcal A_{01}^{\alpha,\beta,\gamma}\cong\mathcal A_{01}^{\beta,\gamma,\alpha}\cong\mathcal A_{01}^{\gamma,\alpha,\beta}$, &
$\mathcal A_{01}^{\alpha,\beta,\gamma}\cong\mathcal A_{01}^{1/\gamma,1/\beta,1/\alpha}$ \ ($\alpha\beta\gamma\neq0$),\\[2pt]
$\mathcal A_{02}^{\alpha}\cong\mathcal A_{02}^{1/\alpha}$ \ ($\alpha\neq0$), \quad
$\mathcal A_{03}^{\alpha}\cong\mathcal A_{03}^{1/\alpha}$, &
$\mathcal A_{04}^{\alpha,\beta}\cong\mathcal A_{04}^{1/\beta,1/\alpha}$ \ ($\alpha\beta\neq0$),\\[2pt]
$\mathcal A_{06}^{\alpha}\cong\mathcal A_{06}^{1/\alpha}$ \ ($\alpha\neq0$), \quad
$\mathcal A_{14}^{\alpha}\cong\mathcal A_{14}^{-\alpha}$, &
$\mathcal A_{29}^{\alpha}\cong\mathcal A_{29}^{-\alpha}$, \\[2pt]
$\mathcal A_{37}^{\alpha}\cong\mathcal A_{37}^{1/\alpha}$ \ ($\alpha\neq0$), \quad 
$\mathcal A_{40}^{\alpha}\cong\mathcal A_{40}^{1/\alpha}$. &
\end{tabular}
\end{center}
Restrictions: $\alpha\neq1$ in $\mathcal A_{02}^{\alpha}$; $\alpha\neq0$ in $\mathcal A_{03}^{\alpha}$;
$\alpha\neq-1$ in $\mathcal A_{09}^{\alpha}$; $\alpha\neq0$ in $\mathcal A_{40}^{\alpha}$.

\begin{longtable}{l|l}
\hline
\endfirsthead
\hline
\endhead
\hline
\endfoot
$\mathcal B_{01}^{\alpha,\beta}$ & \begin{tabular}[t]{@{}l@{\hspace{1.5em}}l@{\hspace{1.5em}}l@{}}$\{231\}=e_1$ & $\{232\}=\alpha e_2$ & $\{233\}=\beta e_3$\end{tabular}\\
\hline
$\mathcal B_{02}^{\alpha}$ & \begin{tabular}[t]{@{}l@{\hspace{1.5em}}l@{\hspace{1.5em}}l@{}}$\{231\}=e_1$ & $\{232\}=e_1+e_2$ & $\{233\}=\alpha e_3$\end{tabular}\\
\hline
$\mathcal B_{03}^{\alpha}$ & \begin{tabular}[t]{@{}l@{\hspace{1.5em}}l@{\hspace{1.5em}}l@{}}$\{231\}=e_1$ & $\{232\}=\alpha e_2$ & $\{233\}=e_2+\alpha e_3$\end{tabular}\\
\hline
$\mathcal B_{04}$ & \begin{tabular}[t]{@{}l@{\hspace{1.5em}}l@{\hspace{1.5em}}l@{}}$\{231\}=e_1$ & $\{232\}=e_1+e_2$ & $\{233\}=e_2+e_3$\end{tabular}\\
\hline
$\mathcal B_{05}^{\alpha,\beta}$ & \begin{tabular}[t]{@{}l@{\hspace{1.5em}}l@{\hspace{1.5em}}l@{\hspace{1.5em}}l@{}}$\{231\}=-\alpha e_2$ & $\{311\}=\alpha e_1$ & $\{312\}=(\alpha+1)e_2$ & $\{313\}=\beta e_3$\end{tabular}\\
\hline
$\mathcal B_{06}^{\alpha,\beta}$ & \begin{tabular}[t]{@{}l@{\hspace{1.5em}}l@{\hspace{1.5em}}l@{}}$\{121\}=e_2$ & $\{231\}=-\alpha e_2$ & $\{311\}=\alpha e_1$\\
 $\{312\}=(\alpha+1)e_2$ & $\{313\}=\beta e_3$ &\end{tabular}\\
\hline
$\mathcal B_{07}^{\alpha}$ & \begin{tabular}[t]{@{}l@{\hspace{1.5em}}l@{\hspace{1.5em}}l@{}}$\{231\}=e_2$ & $\{311\}=-e_1+e_2$ & $\{313\}=\alpha e_3$\end{tabular}\\
\hline
$\mathcal B_{08}^{\alpha}$ & \begin{tabular}[t]{@{}l@{\hspace{1.5em}}l@{\hspace{1.5em}}l@{\hspace{1.5em}}l@{}}$\{121\}=e_2$ & $\{231\}=e_2$ & $\{311\}=-e_1+e_2$ & $\{313\}=\alpha e_3$\end{tabular}\\
\hline
$\mathcal B_{09}^{\alpha}$ & \begin{tabular}[t]{@{}l@{\hspace{1.5em}}l@{\hspace{1.5em}}l@{\hspace{1.5em}}l@{}}$\{231\}=e_1$ & $\{232\}=2e_2$ & $\{233\}=\alpha e_3$ & $\{311\}=e_2$\end{tabular}\\
\hline
$\mathcal B_{10}^{\alpha}$ & \begin{tabular}[t]{@{}l@{\hspace{1.5em}}l@{\hspace{1.5em}}l@{\hspace{1.5em}}l@{}}$\{121\}=e_2$ & $\{231\}=e_1$ & $\{232\}=2e_2$ & $\{233\}=\alpha e_3$\end{tabular}\\
\hline
$\mathcal B_{11}^{\alpha}$ & \begin{tabular}[t]{@{}l@{\hspace{1.5em}}l@{\hspace{1.5em}}l@{}}$\{121\}=e_2$ & $\{231\}=e_1$ & $\{232\}=2e_2$\\
 $\{233\}=\alpha e_3$ & $\{311\}=e_2$ &\end{tabular}\\
\hline
$\mathcal B_{12}^{\alpha}$ & \begin{tabular}[t]{@{}l@{\hspace{1.5em}}l@{\hspace{1.5em}}l@{\hspace{1.5em}}l@{}}$\{121\}=\alpha e_1$ & $\{122\}=(\alpha+1)e_2$ & $\{123\}=e_3$ & $\{231\}=-\alpha e_2$\\
 $\{311\}=\alpha e_1$ & $\{312\}=(\alpha+1)e_2$ & $\{313\}=e_3$ &\end{tabular}\\
\hline
$\mathcal B_{13}^{\alpha}$ & \begin{tabular}[t]{@{}l@{\hspace{1.5em}}l@{\hspace{1.5em}}l@{\hspace{1.5em}}l@{}}$\{121\}=\alpha e_1$ & $\{122\}=(\alpha+1)e_2$ & $\{123\}=e_3$ & $\{231\}=-\alpha e_2$\\
 $\{311\}=\alpha e_1+e_2$ & $\{312\}=(\alpha+1)e_2$ & $\{313\}=e_3$ &\end{tabular}\\
\hline
$\mathcal B_{14}^{\alpha}$ & \begin{tabular}[t]{@{}l@{\hspace{1.5em}}l@{\hspace{1.5em}}l@{\hspace{1.5em}}l@{}}$\{121\}=\alpha e_1$ & $\{122\}=(\alpha+1)e_2$ & $\{123\}=e_3$ & $\{311\}=e_2$\end{tabular}\\
\hline
$\mathcal B_{15}^{\alpha}$ & \begin{tabular}[t]{@{}l@{\hspace{1.5em}}l@{\hspace{1.5em}}l@{}}$\{231\}=-\alpha e_2$ & $\{232\}=-\alpha e_3$ & $\{311\}=\alpha e_1$\\
 $\{312\}=(\alpha+1)e_2$ & $\{313\}=(\alpha+2)e_3$ &\end{tabular}\\
\hline
$\mathcal B_{16}^{\alpha}$ & \begin{tabular}[t]{@{}l@{\hspace{1.5em}}l@{\hspace{1.5em}}l@{\hspace{1.5em}}l@{}}$\{121\}=e_2$ & $\{122\}=e_3$ & $\{231\}=-\alpha e_2$ & $\{232\}=-\alpha e_3$\\
 $\{311\}=\alpha e_1$ & $\{312\}=(\alpha+1)e_2$ & $\{313\}=(\alpha+2)e_3$ &\end{tabular}\\
\hline
$\mathcal B_{17}^{\alpha}$ & \begin{tabular}[t]{@{}l@{\hspace{1.5em}}l@{\hspace{1.5em}}l@{}}$\{121\}=\alpha e_1$ & $\{122\}=(\alpha+1)e_2$ & $\{123\}=(\alpha+2)e_3$\\
 $\{311\}=(-\alpha-1)e_2$ & $\{312\}=(-\alpha-1)e_3$ &\end{tabular}\\
\hline
$\mathcal B_{18}$ & \begin{tabular}[t]{@{}l@{\hspace{1.5em}}l@{\hspace{1.5em}}l@{\hspace{1.5em}}l@{}}$\{121\}=-2e_1+e_2$ & $\{122\}=-e_2+e_3$ & $\{311\}=e_2$ & $\{312\}=e_3$\end{tabular}\\
\hline
$\mathcal B_{19}^{\alpha}$ & \begin{tabular}[t]{@{}l@{\hspace{1.5em}}l@{\hspace{1.5em}}l@{\hspace{1.5em}}l@{}}$\{121\}=e_1+\alpha e_2$ & $\{122\}=2e_2+\alpha e_3$ & $\{123\}=3e_3$ & $\{231\}=e_1$\\
 $\{232\}=2e_2$ & $\{233\}=3e_3$ & $\{311\}=-2e_2$ & $\{312\}=-2e_3$\end{tabular}\\
\hline
$\mathcal B_{20}$ & \begin{tabular}[t]{@{}l@{\hspace{1.5em}}l@{\hspace{1.5em}}l@{}}$\{121\}=e_2$ & $\{122\}=e_3$ & $\{231\}=e_1$\\
 $\{232\}=2e_2$ & $\{233\}=3e_3$ &\end{tabular}\\
\hline
$\mathcal B_{21}^{\alpha,\beta}$ & \begin{tabular}[t]{@{}l@{\hspace{1.5em}}l@{\hspace{1.5em}}l@{}}$\{121\}=(-\alpha-\beta)e_1$ & $\{122\}=(-\alpha-\beta)e_2$ & $\{123\}=(-\alpha-\beta+1)e_3$\\
 $\{231\}=\alpha e_3$ & $\{312\}=\beta e_3$ &\end{tabular}\\
\hline
$\mathcal B_{22}^{\alpha}$ & \begin{tabular}[t]{@{}l@{\hspace{1.5em}}l@{\hspace{1.5em}}l@{}}$\{121\}=(-\alpha-1)e_1+e_3$ & $\{122\}=(-\alpha-1)e_2$ & $\{123\}=-\alpha e_3$\\
 $\{231\}=e_3$ & $\{312\}=\alpha e_3$ &\end{tabular}\\
\hline
$\mathcal B_{23}^{\alpha}$ & \begin{tabular}[t]{@{}l@{\hspace{1.5em}}l@{\hspace{1.5em}}l@{}}$\{121\}=- 2\alpha e_1$ & $\{122\}=- 2\alpha e_2$ & $\{123\}=(1-2\alpha)e_3$\\
 $\{231\}=\alpha e_3$ & $\{311\}=e_3$ & $\{312\}=\alpha e_3$\end{tabular}\\
\hline
$\mathcal B_{24}$ & \begin{tabular}[t]{@{}l@{\hspace{1.5em}}l@{\hspace{1.5em}}l@{}}$\{121\}=-2e_1$ & $\{122\}=-2e_2+e_3$ & $\{123\}=-e_3$\\
 $\{231\}=e_3$ & $\{311\}=e_3$ & $\{312\}=e_3$\end{tabular}\\
\hline
$\mathcal B_{25}^{\alpha}$ & \begin{tabular}[t]{@{}l@{\hspace{1.5em}}l@{\hspace{1.5em}}l@{}}$\{121\}=e_3$ & $\{122\}=\alpha e_3$ & $\{231\}=e_1$\\
 $\{232\}=e_2$ & $\{233\}=2e_3$ & $\{311\}=e_3$\end{tabular}\\
\hline
$\mathcal B_{26}$ & \begin{tabular}[t]{@{}l@{\hspace{1.5em}}l@{\hspace{1.5em}}l@{}}$\{122\}=e_3$ & $\{231\}=e_1$ & $\{232\}=e_2$\\
 $\{233\}=2e_3$ & $\{311\}=e_3$ &\end{tabular}\\
\hline
$\mathcal B_{27}^{\beta}$ & \begin{tabular}[t]{@{}l@{\hspace{1.5em}}l@{\hspace{1.5em}}l@{}}$\{121\}=\beta e_3$ & $\{231\}=e_1+e_3$ & $\{232\}=e_2$\\
 $\{233\}=2e_3$ & $\{312\}=-e_3$ &\end{tabular}\\
\hline
$\mathcal B_{28}$ & \begin{tabular}[t]{@{}l@{\hspace{1.5em}}l@{\hspace{1.5em}}l@{}}$\{121\}=2e_3$ & $\{122\}=e_3$ & $\{231\}=e_1+e_3$\\
 $\{232\}=e_2$ & $\{233\}=2e_3$ & $\{312\}=-e_3$\end{tabular}\\
\hline
$\mathcal B_{29}^{\alpha}$ & \begin{tabular}[t]{@{}l@{\hspace{1.5em}}l@{\hspace{1.5em}}l@{}}$\{121\}=e_3$ & $\{231\}=-\alpha e_2$ & $\{311\}=\alpha e_1$\\
 $\{312\}=(\alpha+1)e_2$ & $\{313\}=(\alpha+1)e_3$ &\end{tabular}\\
\hline
$\mathcal B_{30}$ & \begin{tabular}[t]{@{}l@{\hspace{1.5em}}l@{\hspace{1.5em}}l@{}}$\{121\}=e_2+e_3$ & $\{231\}=-e_2$ & $\{311\}=e_1$\\
 $\{312\}=2e_2$ & $\{313\}=2e_3$ &\end{tabular}\\
\hline
$\mathcal B_{31}$ & \begin{tabular}[t]{@{}l@{\hspace{1.5em}}l@{\hspace{1.5em}}l@{}}$\{121\}=-e_2+e_3$ & $\{231\}=e_1$ & $\{232\}=2e_2$\\
 $\{233\}=2e_3$ & $\{311\}=e_3$ &\end{tabular}\\
\hline
$\mathcal B_{32}^{\alpha}$ & \begin{tabular}[t]{@{}l@{\hspace{1.5em}}l@{\hspace{1.5em}}l@{}}$\{121\}=e_2$ & $\{231\}=e_1$ & $\{232\}=2e_2$\\
 $\{233\}=2e_3$ & $\{311\}=\alpha e_3$ &\end{tabular}\\
\hline
$\mathcal B_{33}$ & \begin{tabular}[t]{@{}l@{\hspace{1.5em}}l@{\hspace{1.5em}}l@{}}$\{121\}=e_3$ & $\{231\}=e_2$ & $\{311\}=-e_1+e_2$\end{tabular}\\
\hline
$\mathcal B_{34}^{\alpha}$ & \begin{tabular}[t]{@{}l@{\hspace{1.5em}}l@{\hspace{1.5em}}l@{\hspace{1.5em}}l@{}}$\{121\}=\alpha e_1$ & $\{122\}=e_1+\alpha e_2$ & $\{123\}=(\alpha+1)e_3$ & $\{312\}=-\alpha e_3$\end{tabular}\\
\hline
$\mathcal B_{35}^{\alpha}$ & \begin{tabular}[t]{@{}l@{\hspace{1.5em}}l@{\hspace{1.5em}}l@{}}$\{122\}=e_1$ & $\{123\}=e_3$ & $\{232\}=\alpha e_3$\end{tabular}\\
\hline
$\mathcal B_{36}$ & \begin{tabular}[t]{@{}l@{\hspace{1.5em}}l@{\hspace{1.5em}}l@{}}$\{121\}=-e_1$ & $\{122\}=e_1-e_2+e_3$ & $\{312\}=e_3$\end{tabular}\\
\hline
$\mathcal B_{37}$ & \begin{tabular}[t]{@{}l@{\hspace{1.5em}}l@{\hspace{1.5em}}l@{\hspace{1.5em}}l@{}}$\{121\}=-e_1$ & $\{122\}=-e_1-e_2$ & $\{123\}=-2e_3$ & $\{231\}=e_1$\\
 $\{232\}=e_1+e_2$ & $\{233\}=2e_3$ & $\{312\}=e_3$ &\end{tabular}\\
\hline
$\mathcal B_{38}$ & \begin{tabular}[t]{@{}l@{\hspace{1.5em}}l@{\hspace{1.5em}}l@{\hspace{1.5em}}l@{}}$\{122\}=e_3$ & $\{231\}=e_1$ & $\{232\}=e_1+e_2$ & $\{233\}=2e_3$\end{tabular}\\
\hline
$\mathcal B_{39}^{\alpha}$ & \begin{tabular}[t]{@{}l@{\hspace{1.5em}}l@{\hspace{1.5em}}l@{\hspace{1.5em}}l@{}}$\{231\}=-\alpha e_2$ & $\{311\}=\alpha e_1$ & $\{312\}=(\alpha+1)e_2$ & $\{313\}=e_2+(\alpha+1)e_3$\end{tabular}\\
\hline
$\mathcal B_{40}^{\alpha}$ & \begin{tabular}[t]{@{}l@{\hspace{1.5em}}l@{\hspace{1.5em}}l@{}}$\{121\}=e_2$ & $\{231\}=-\alpha e_2$ & $\{311\}=\alpha e_1$\\
 $\{312\}=(\alpha+1)e_2$ & $\{313\}=e_2+(\alpha+1)e_3$ &\end{tabular}\\
\hline
$\mathcal B_{41}$ & \begin{tabular}[t]{@{}l@{\hspace{1.5em}}l@{\hspace{1.5em}}l@{}}$\{231\}=e_2$ & $\{311\}=-e_1+e_2$ & $\{313\}=e_2$\end{tabular}\\
\hline
$\mathcal B_{42}$ & \begin{tabular}[t]{@{}l@{\hspace{1.5em}}l@{\hspace{1.5em}}l@{}}$\{122\}=e_2$ & $\{123\}=e_2+e_3$ & $\{231\}=-e_2$\end{tabular}\\
\hline
$\mathcal B_{43}$ & \begin{tabular}[t]{@{}l@{\hspace{1.5em}}l@{\hspace{1.5em}}l@{\hspace{1.5em}}l@{}}$\{122\}=e_2$ & $\{123\}=e_2+e_3$ & $\{231\}=-e_2$ & $\{311\}=e_2$\end{tabular}\\
\hline
$\mathcal B_{44}$ & \begin{tabular}[t]{@{}l@{\hspace{1.5em}}l@{\hspace{1.5em}}l@{\hspace{1.5em}}l@{}}$\{121\}=e_2$ & $\{231\}=e_1$ & $\{232\}=2e_2$ & $\{233\}=e_2+2e_3$\end{tabular}\\
\hline
$\mathcal B_{45}$ & \begin{tabular}[t]{@{}l@{\hspace{1.5em}}l@{\hspace{1.5em}}l@{\hspace{1.5em}}l@{}}$\{231\}=e_1$ & $\{232\}=2e_2$ & $\{233\}=e_2+2e_3$ & $\{311\}=e_2$\end{tabular}\\
\end{longtable}

\noindent Isomorphisms between the algebras of type II:
\begin{center}
$\mathcal B_{01}^{\alpha,\beta}\cong\mathcal B_{01}^{\beta,\alpha}$, \quad
$\mathcal B_{21}^{\alpha,\beta}\cong\mathcal B_{21}^{\beta,\alpha}$, \quad
$\mathcal B_{19}^{\alpha}\cong\mathcal B_{19}^{-\alpha}$, \quad
$\mathcal B_{25}^{\alpha}\cong\mathcal B_{25}^{-\alpha}$, \quad
$\mathcal B_{32}^{\alpha}\cong\mathcal B_{32}^{1/\alpha}$ \ ($\alpha\neq0$).
\end{center}
Restrictions:
$\alpha\neq0$ and $\beta\neq\alpha$ in $\mathcal B_{05}^{\alpha,\beta}$;
$\beta\neq\alpha$ in $\mathcal B_{06}^{\alpha,\beta}$;
$\alpha\neq-1$ in $\mathcal B_{07}^{\alpha}$;
$\alpha\neq-1,0$ in $\mathcal B_{08}^{\alpha}$;
$\alpha\neq2$ in $\mathcal B_{10}^{\alpha}$, $\mathcal B_{11}^{\alpha}$;
$\alpha\neq0,1$ in $\mathcal B_{12}^{\alpha}$, $\mathcal B_{13}^{\alpha}$;
$\alpha\neq0$ in $\mathcal B_{14}^{\alpha}$, $\mathcal B_{15}^{\alpha}$, $\mathcal B_{34}^{\alpha}$,
$\mathcal B_{35}^{\alpha}$, $\mathcal B_{39}^{\alpha}$;
$\alpha\neq-1$ in $\mathcal B_{17}^{\alpha}$;
$(\alpha,\beta)\neq(0,0)$ in $\mathcal B_{21}^{\alpha,\beta}$.

\medskip
\noindent The excluded values of the parameters give algebras which are isomorphic to members of other
families of the lists:
\begin{center}
\begin{tabular}{llll}
$\mathcal A_{02}^{1}\cong\mathcal A_{04}^{0,1}$, &
$\mathcal A_{03}^{0}\cong\mathcal A_{02}^{0}$, &
$\mathcal A_{09}^{-1}\cong\mathcal A_{13}^{-1}\cong\mathcal A_{40}^{0}$, &
$\mathcal B_{05}^{0,\beta}\cong\mathcal B_{01}^{0,\beta}$,\\[2pt]
$\mathcal B_{05}^{\alpha,\alpha}\cong\mathcal B_{06}^{\alpha,\alpha}\cong\mathcal B_{21}^{0,-\alpha}$, &
$\mathcal B_{07}^{-1}\cong\mathcal B_{08}^{-1}\cong\mathcal B_{22}^{0}$, &
$\mathcal B_{08}^{0}\cong\mathcal B_{06}^{-1,0}$,&
$\mathcal B_{10}^{2}\cong\mathcal B_{11}^{2}\cong\mathcal B_{32}^{0}$, \\[2pt]
$\mathcal B_{12}^{0}\cong\mathcal B_{01}^{0,1}$, &
$\mathcal B_{12}^{1}\cong\mathcal B_{13}^{1}\cong\mathcal B_{27}^{0}$, &
$\mathcal B_{13}^{0}\cong\mathcal B_{14}^{0}\cong\mathcal B_{29}^{0}$, & 
$\mathcal B_{15}^{0}\cong\mathcal B_{01}^{0,2}$, \\[2pt]
$\mathcal B_{17}^{-1}\cong\mathcal B_{01}^{0,-1}$, &
$\mathcal B_{21}^{0,0}\cong\mathcal B_{01}^{0,0}$, &
$\mathcal B_{34}^{0}\cong\mathcal B_{35}^{0}\cong\mathcal B_{03}^{0}$,& 
$\mathcal B_{39}^{0}\cong\mathcal B_{02}^{0}$.  
\end{tabular}
\end{center}
In particular, no algebra of the lists is a member of a family of the lists (for the admissible values of
the parameters), except for the indicated isomorphisms inside the families.

\begin{proof}[Proof of Theorem~A]
By Lemma~\ref{lem:bracket}, an algebra with non-zero bracket is isomorphic to $\mathfrak L$.
From now on the bracket is zero, ${\rm P}={\rm P}(L_1,L_2,L_3)$ and, by Lemma~\ref{lem:tri}, the
matrices $L_1,L_2,L_3$ are upper triangular; we write $E_{ij}$ for the matrix units.
We first consider the algebras of type I, then the algebras of type II, and finally we show that the
algebras of the lists are pairwise non-isomorphic.

\medskip\noindent{\bf Algebras of type I.}
Let $u=0$.
By Lemma~\ref{lem:criterion} the matrices $L_1,L_2,L_3$ pairwise commute, and the only other
condition is $L_1e_1+L_2e_2+L_3e_3=0$.
For a common eigenvector $v$ we have $L_kv=\chi_kv$; the vector $(\chi_1,\chi_2,\chi_3)$ is called the
\emph{eigenvalue vector} of $v$.
Since the $L_k$ commute, $\C^3$ is the direct sum of the subspaces $V_\chi$ on which every
$L_k-\chi_k$ is nilpotent (the common generalized eigenspaces); an isomorphism maps these
subspaces onto each other.
We consider three cases.
\begin{enumerate}
\item[{\bf Case:}] I.A. {\it The matrices $L_1,L_2,L_3$ are simultaneously diagonalizable.}
In a basis of common eigenvectors $L_ke_i=\chi_k^{(i)}e_i$, and $u=0$ means $\chi_i^{(i)}=0$.
The multiplication becomes $\{e_i,e_j,e_i\}=\alpha_{ij}e_i$ ($i\ne j$) and all other products of basis
vectors are zero; conversely every $\alpha=(\alpha_{ij})\in\C^6$ gives a post-$3$-Lie algebra, which we denote
by $\mathcal D^{\alpha}$ (we need $\alpha\neq0$, since the products are non-zero).
The basis vectors $e_i,e_j$ have the same eigenvalue vector iff $\alpha_{ik}=\alpha_{jk}=0$ and
$\alpha_{ij}+\alpha_{ji}=0$ ($k$ the third index).
\begin{itemize}
\item {\it The three eigenvalue vectors are pairwise different.}
Then the common eigenvectors are determined up to order and scaling.
The change $e_i\mapsto t_ie_i$ multiplies the pair $(\alpha_{ij},\alpha_{ji})$ by $t_it_j$, and the three
numbers $t_1t_2$, $t_2t_3$, $t_3t_1$ are arbitrary non-zero numbers.
Hence $\mathcal D^{\alpha}$ is determined by the three ``states''
\begin{center}
$s_{12}=[\alpha_{12}:-\alpha_{21}]$, \qquad $s_{23}=[\alpha_{23}:-\alpha_{32}]$, \qquad $s_{31}=[\alpha_{31}:-\alpha_{13}]$,
\end{center}
each of which is either a point of $\mathbb P^1$ or the symbol $\varnothing$ (if both coordinates vanish), up to the
permutations of the basis vectors.
We write the point $[1:s]$ as $s\in\C$ and $[0:1]$ as $\infty$; thus, for example, $s_{12}=s\in\C$ means
$\{121\}=e_1$, $\{122\}=se_2$ (up to scaling), and $s_{12}=\infty$ means $\{122\}=e_2$, $\{121\}=0$.
The cyclic permutation $e_1\mapsto e_2\mapsto e_3\mapsto e_1$ permutes $(s_{12},s_{23},s_{31})$ cyclically,
and the transposition $e_2\leftrightarrow e_3$ maps $(s_{12},s_{23},s_{31})$ to
$(s_{31}^{-1},s_{23}^{-1},s_{12}^{-1})$, where $[x:y]^{-1}=[y:x]$.
Using these permutations we obtain the following normal forms:
if no state is $\varnothing$ and either no state is $\infty$ or no state is $0$ (in the latter case we first
apply $e_2\leftrightarrow e_3$), we get $\mathcal A_{01}^{\alpha,\beta,\gamma}$ with $(\alpha,\beta,\gamma)=(s_{12},s_{23},s_{31})$;
if no state is $\varnothing$ and among the states there are both $0$ and $\infty$, then after a
cyclic permutation $(s_{12},s_{23},s_{31})$ is $(\infty,0,\alpha)$ or $(\infty,\alpha,0)$, which gives
$\mathcal A_{02}^{\alpha}$ and $\mathcal A_{03}^{\alpha}$;
if exactly one state is $\varnothing$, we may assume that it is $s_{31}$; then, applying if necessary the
transposition $e_1\leftrightarrow e_3$ (which maps $(s_{12},s_{23})$ to $(s_{23}^{-1},s_{12}^{-1})$), we get
$\mathcal A_{04}^{\alpha,\beta}$ with $(\alpha,\beta)=(s_{12},s_{23})$, or $(s_{12},s_{23})=(0,\infty)$, which gives
$\mathcal A_{05}$, or $(s_{12},s_{23})=(\infty,0)$;
if two states are $\varnothing$, we get $\mathcal A_{06}^{\alpha}$.
The isomorphisms between these normal forms induced by the permutations are exactly the isomorphisms
listed after Theorem~A.
The data $(s_{12},s_{23},s_{31})=(\infty,0,\varnothing)$ give the algebra $\{122\}=e_2$, $\{232\}=e_2$, in which
$e_1$ and $e_3$ have the same eigenvalue vector; it is considered below.
\item {\it Two eigenvalue vectors coincide}, say those of $e_1$ and $e_2$, i.e. $\alpha_{13}=\alpha_{23}=0$ and
$\alpha_{21}=-\alpha_{12}$.
Then every basis of $W=\langle e_1,e_2\rangle$ consists of common eigenvectors, and the algebra is determined by
$\lambda=\alpha_{12}$ and the eigenvalue vector $(-\alpha_{32},\alpha_{31},0)$ of $e_3$.
By Lemma~\ref{lem:basechange}, a change of basis $g=A\oplus(c)$ ($A\in\GL(W)$) multiplies $\lambda$ by $\det A$
and maps $(-\alpha_{32},\alpha_{31})$ to $c\det(A)A^{-1}(-\alpha_{32},\alpha_{31})^T$.
Hence we get three algebras: $\lambda\neq0$, $(\alpha_{31},\alpha_{32})\neq(0,0)$ (an algebra isomorphic to
$\mathcal A_{04}^{0,1}$, and also to $\mathcal A_{02}^{1}$); $\lambda\neq0$, $\alpha_{31}=\alpha_{32}=0$
($\mathcal A_{06}^{1}$); $\lambda=0$ (an algebra isomorphic to $\mathcal A_{06}^{0}$, and also to the algebra
$\{122\}=e_2$, $\{232\}=e_2$ above).
They are pairwise non-isomorphic, since the operators $L_k$ vanish on the $2$-dimensional common eigenspace
only in the last case and on the $1$-dimensional one only in the second case.
\item If all three eigenvalue vectors coincide, then $\alpha=0$ and the products are zero.
\end{itemize}
Since the dimensions of the common eigenspaces are invariants, this completes the classification of the
algebras of Case~I.A: they are the algebras $\mathcal A_{01}$--$\mathcal A_{06}$ (the algebras of this list
with two coinciding eigenvalue vectors are $\mathcal A_{04}^{0,1}$, $\mathcal A_{06}^{0}$ and $\mathcal A_{06}^{1}$;
this is why $\mathcal A_{02}^{1}\cong\mathcal A_{04}^{0,1}$ is excluded).

\item[{\bf Case:}] I.B. {\it There are two different eigenvalue vectors, and the matrices are not
diagonalizable.}
Then, in a suitable basis,
\begin{center}
$L_k=\chi_k(E_{11}+E_{22})+\psi_kE_{33}+\nu_kE_{12}$ \quad with \quad $\nu\ne0$, \ $\chi\ne\psi$,
\end{center}
and $u=0$ means
\[
\chi=(-n_2,0,x),\qquad \psi=(y_1,y_2,0),\qquad \nu=(n_1,n_2,n_3).
\]
The basis changes $g=\begin{pmatrix}a&b&0\\0&d&0\\0&0&f\end{pmatrix}$ preserve this form and act by
\begin{longtable}{lcllcllcl}
$n_1$&$\mapsto$&$\frac{df}{a}(dn_1-bn_2)$, & 
$n_2$&$\mapsto$&$ dfn_2$, & 
$n_3$&$\mapsto$&$ d^2n_3$, \\ 
$x$&$\mapsto$&$ adx$, & 
$y_1$&$\mapsto$&$ f(dy_1-by_2)$, & 
$y_2$&$\mapsto$&$ afy_2$.
\end{longtable}
If $n_2\neq0$ we make $n_1=0$, $n_2=1$ and get $\mathcal A_{07}$--$\mathcal A_{13}$ according to whether
$n_3,x,y_2$ vanish; if $n_2=0$ we get $\mathcal A_{14}$--$\mathcal A_{26}$.
For $n_2=y_2=0$, $n_1=n_3=1$ the data $(1,0,1;\ x;\ y_1,0)$ and $(1,0,1;\ tx;\ ty_1,0)$, $t\neq0$, give
isomorphic algebras, so we may assume
\begin{center}$(x,y_1)=(1,\alpha)$ or $(x,y_1)=(0,1)$;\end{center}  this gives
$\mathcal A_{15}^{\alpha}$ and $\mathcal A_{16}$.
The condition $\chi\neq\psi$ excludes the data of $\mathcal A_{09}^{-1}$, $\mathcal A_{13}^{-1}$ and
the data $(1,0,1;\ 0;\ 0,0)$; the corresponding algebras $\mathcal A_{13}^{-1}$ and $\mathcal A_{37}^{0}$ have one
eigenvalue vector and appear in Case~I.C.
In the following list, the second column gives the data $(n_1,n_2,n_3;\ x;\ y_1,y_2)$ of the
algebras in the first column.
\begin{center}
\begin{tabular}{lll|lll}
\hline
$\mathcal A_{07}^{\alpha,\beta},$ & 
$\mathcal A_{08}^{\alpha},$ & 
$\mathcal A_{09}^{\alpha}$ &
$(0,1,1;\ 1;\ \alpha,\beta),$ & 
$(0,1,1;\ 0;\ \alpha,1),$& 
$(0,1,1;\ 0;\ \alpha,0)$\\

$\mathcal A_{10}^{\alpha},$& 
$\mathcal A_{11}^{\alpha},$& 
$\mathcal A_{12}^{\alpha}$& 
$(0,1,0;\ 1;\ \alpha,1),$& 
$(0,1,0;\ 1;\ \alpha,0),$& 
$(0,1,0;\ 0;\ \alpha,1)$\\

$\mathcal A_{13}^{\alpha},$ &   
$\mathcal A_{14}^{\alpha},$ &  
$\mathcal A_{15}^{\alpha}$& 
$(0,1,0;\ 0;\ \alpha,0),$& 
$(1,0,1;\ \alpha;\ 0,1),$&
$(1,0,1;\ 1;\ \alpha,0)$\\

$\mathcal A_{16},$ &   
$\mathcal A_{17}$, & 
$\mathcal A_{18}$ &
$(1,0,1;\ 0;\ 1,0),$&
$(1,0,0;\ 0;\ 0,1),$& 
$(1,0,0;\ 1;\ 0,1)$\\

$\mathcal A_{19},$ &   
$\mathcal A_{20},$ & 
$\mathcal A_{21}$ &
$(1,0,0;\ 1;\ 0,0),$ &
$(1,0,0;\ 0;\ 1,0),$& 
$(1,0,0;\ 1;\ 1,0)$\\

$\mathcal A_{22},$ & 
$\mathcal A_{23},$ & 
$\mathcal A_{24}$ & 
$(0,0,1;\ 0;\ 0,1),$& 
$(0,0,1;\ 1;\ 0,1),$& 
$(0,0,1;\ 1;\ 0,0)$\\

$\mathcal A_{25},$& 
$\mathcal A_{26}$ && 
$(0,0,1;\ 0;\ 1,0),$& $(0,0,1;\ 1;\ 1,0)$\\
\hline
\end{tabular}
\end{center}

\item[{\bf Case:}] I.C. {\it There is one eigenvalue vector, and the matrices are not diagonalizable.}
Then $L_k=\chi_k\cdot1+N_k$ with $N_k$ strictly upper triangular,
$N_k=p_kE_{12}+q_kE_{13}+r_kE_{23}$, not all zero.
The $N_k$ commute iff $p_ir_j=p_jr_i$ for all $i,j$, and $u=0$ determines
$\chi_i=-(N_1e_1+N_2e_2+N_3e_3)_i$.
Since $p$ and $r$ are proportional, after a change of basis the span of $N_1,N_2,N_3$ is one of
\begin{center}
$\langle E_{13}\rangle$, \quad $\langle E_{12}+E_{23}\rangle$, \quad $\langle E_{12}+E_{23},E_{13}\rangle$,
\quad $\langle E_{13},E_{23}\rangle$, \quad $\langle E_{12},E_{13}\rangle$.
\end{center}
Writing $N_k=\sum_mv_m(e_k)X_m$ for a basis $X_m$ of this span, the coefficient vectors $v_m$ are
normalized by the basis changes preserving the span.
For the spans $\langle E_{13},E_{23}\rangle$ and $\langle E_{12},E_{13}\rangle$ this action contains
the transformations $R\mapsto C^TRC$ of a $2\times2$ block $R$ of coefficients; a $2\times2$ matrix
$R$ can be brought by such transformations to one of
\begin{center}
$\begin{pmatrix}1&0\\0&1\end{pmatrix}$, \qquad $\begin{pmatrix}0&-1\\1&1\end{pmatrix}$, \qquad
$\begin{pmatrix}0&1\\\alpha&0\end{pmatrix}$ \ ($\alpha\ne0,1$)
\end{center}
or to a singular matrix (this is checked by an explicit computation with the symmetric and skew-symmetric
parts of $R$).
Let us show how this works for the span $\langle J,J^2\rangle$, $J=E_{12}+E_{23}$, $J^2=E_{13}$
(the other spans are treated in the same way).
Here $N_k=v_1(e_k)J+v_2(e_k)J^2$, $v_1\neq0$, and a basis change by an upper triangular matrix
reduces $v_1$ to one of $e_3^*$, $e_2^*$, $e_1^*$ (according to the last non-zero coordinate of $v_1$).
Let $v_1=e_2^*$ and $v_2=y\,e_1^*+x\,e_2^*+\beta\,e_3^*$, that is,
\[
N_1=yJ^2,\qquad N_2=J+xJ^2,\qquad N_3=\beta J^2 .
\]
By Lemma~\ref{lem:basechange}, the basis change $e_3\mapsto e_3+ce_2$ keeps $v_1$ and replaces
$(y,x,\beta)$ by $(y,\ x+c(1-\beta),\ \beta)$; the basis change $e_3\mapsto e_3+ce_1$ replaces $(y,x,\beta)$
by $(y-c\beta,\ x,\ \beta)$; and the basis change $e_1\mapsto ae_1$, $e_2\mapsto as e_2$, $e_3\mapsto as^2e_3$
with $a^2s^3=1$ replaces $(y,x,\beta)$ by $(s^2y,\ sx,\ \beta)$; in all cases $\chi$ is again determined by $u=0$.
Hence the following holds.
If $\beta\neq0,1$, we make $x=y=0$ and get $\mathcal A_{31}^{\beta}$.
If $\beta=1$, we make $y=0$, and $x$ can only be multiplied by a non-zero number, so we get
$\mathcal A_{31}^{1}$ ($x=0$) or $\mathcal A_{32}$ ($x=1$).
If $\beta=0$, we make $x=0$ and get $\mathcal A_{33}$ ($y\neq0$, after scaling $y=1$) or, for $y=0$, the
algebra $\mathcal A_{31}^{0}$ (with the smaller span $\langle J\rangle$).
In this way we obtain the algebras $\mathcal A_{27}$--$\mathcal A_{43}$ (including $\mathcal A_{37}^{0}$)
and $\mathcal A_{13}^{-1}$.
In the following list the first column contains the algebras, the second column the basis $X_m$
of the span of $N_1,N_2,N_3$, and the third column the coefficient vectors $v_1;\ v_2$; an algebra
marked with $^*$ is isomorphic to the algebra given by the data (and not equal to it).
\begin{center}
\begin{tabular}{l|l|l}
\hline
$\mathcal A_{27}$, $\mathcal A_{37}^{0}$, $\mathcal A_{13}^{-1\,*}$ & $E_{13}$ & $e_1^*$; \ $e_2^*$; \ $e_3^*$\\
$\mathcal A_{35}^{0}$, $\mathcal A_{31}^{0}$, $\mathcal A_{28}$ & $J$ & $e_1^*$; \ $e_2^*$; \ $e_3^*$\\
$\mathcal A_{29}^{\alpha}$, $\mathcal A_{30}$ & $J,J^2$ & $e_3^*;\ \alpha e_1^*+e_2^*$ \ and \ $e_3^*;\ e_1^*$\\
$\mathcal A_{31}^{\beta}$, $\mathcal A_{32}$, $\mathcal A_{33}$ & $J,J^2$ & $e_2^*;\ \beta e_3^*$ \ and \ $e_2^*;\ e_2^*+e_3^*$ \ and \ $e_2^*;\ e_1^*$\\
$\mathcal A_{34}$, $\mathcal A_{35}^{\gamma}$ & $J,J^2$ & $e_1^*;\ e_3^*$ \ and \ $e_1^*;\ \gamma e_2^*$\\
$\mathcal A_{37}^{1\,*}$, $\mathcal A_{36}$, $\mathcal A_{37}^{\alpha}$ & $E_{13},E_{23}$ &
$e_1^*;\ e_2^*$ \ and \ $-e_2^*;\ e_1^*+e_2^*$ \ and \ $e_2^*;\ \alpha e_1^*$\\
$\mathcal A_{38}$, $\mathcal A_{39}$ & $E_{13},E_{23}$ & $e_3^*;\ e_2^*$ \ and \ $e_3^*;\ e_1^*$\\
$\mathcal A_{40}^{\alpha}$, $\mathcal A_{41}$ & $E_{12},E_{13}$ & $e_2^*;\ \alpha e_3^*$ \ and \ $e_2^*+e_3^*;\ e_3^*$\\
$\mathcal A_{42}$, $\mathcal A_{43}$ & $E_{12},E_{13}$ & $e_2^*;\ e_1^*$ \ and \ $e_3^*;\ e_1^*$\\
\hline
\end{tabular}
\end{center}
\end{enumerate}

\medskip\noindent{\bf Algebras of type II.}
Let $u\neq0$, and let $H$, $p,q,r$ and $x,y,z$ be as in Lemma~\ref{lem:decII}.
This structure is changed by two kinds of basis changes, both computed by
Lemma~\ref{lem:basechange}:
\begin{itemize}
\item \emph{diagonal} $g=\diag(t_1,t_2,t_3)$: $u\mapsto(t_2t_3u_1,t_1t_3u_2,t_1t_2u_3)$,
$H$ keeps its diagonal and $(p,q,r)\mapsto(pt_2/t_1,\ qt_3/t_1,\ rt_3/t_2)$;
\item \emph{unipotent} $g=1+aE_{12}+bE_{13}+cE_{23}$ (determinant $1$): the diagonal of $H$ is
unchanged and
\[
p\mapsto p+a(h_1-h_2),\quad r\mapsto r+c(h_2-h_3),\quad q\mapsto q+b(h_1-h_3)+pc-ah_2c-ar+ach_3,
\]
while $u,x,z$ are multiplied by the invertible matrix $g^{-1}$, and $y\mapsto g^{-1}(y+cx-az)$.
The relations of Lemma~\ref{lem:decII} are preserved.
\end{itemize}
In particular, if $h_1\ne h_2$ (resp. $h_2\ne h_3$, $h_1\ne h_3$) we can make $p=0$ (resp. $r=0$, $q=0$),
one entry after another.
We consider two cases.
\begin{enumerate}
\item[{\bf Case:}] $x=y=z=0$.  Then $L_k=u_kH$ and \eqref{eq:crit} holds automatically; the only
condition is \begin{center}$u=L_1e_1+L_2e_2+L_3e_3=Hu$.\end{center}
Take a basis whose first vector is $u$ and in which $H$ is upper triangular (first triangularize the
action of $H$ on ${\rm P}/\C u$); then $u=se_1$, $s\neq0$, and
\begin{center}
$H=\begin{pmatrix}1&p&q\\0&h_2&r\\0&0&h_3\end{pmatrix}$.
\end{center}
Using the unipotent and diagonal changes of basis and, if necessary, the permutation $e_2\leftrightarrow e_3$,
we obtain the Jordan form of $H$ with $u=e_1$:
\begin{itemize}
\item $h_2\neq h_3$: we make $r=0$; if moreover $h_2,h_3\neq1$ we make $p=q=0$ and get $\mathcal B_{01}^{h_2,h_3}$;
 if $h_2=1$ (resp. $h_3=1$) we make $q=0$ (resp. $p=0$) and get $\mathcal B_{01}$ or, if the remaining
 entry is non-zero, $\mathcal B_{02}^{h_3}$ (resp. $\mathcal B_{02}^{h_2}$);
\item $h_2=h_3=h$, $r\neq0$: if $h\neq1$ we make $p=q=0$ and get $\mathcal B_{03}^{h}$; if $h=1$ we make
 $q=0$ and get $\mathcal B_{04}$ ($p\neq0$) or $\mathcal B_{03}^{1}$ ($p=0$);
\item $h_2=h_3=h$, $r=0$: if $h\ne1$ we get $\mathcal B_{01}^{h,h}$; if $h=1$, then after a change of basis
 in $\langle e_2,e_3\rangle$ we get $\mathcal B_{01}^{1,1}$ or $\mathcal B_{02}^{1}$.
\end{itemize}

\item[{\bf Case:}] $(x,y,z)\neq0$.
The relations of Lemma~\ref{lem:decII} determine the diagonal of $H$ up to the free parameters and
leave the following possibilities (in each case the entries $p,q,r$ that are not listed can be
killed by a unipotent change of basis, and then the relations force the remaining vectors to vanish):
\begin{enumerate}[\rm (A)]
\item $x\ne0$, $z\ne0$: $h_1=h_2+1=h_3+2$, $z=\kappa x$ ($\kappa\ne0$), $y=0$ after cleaning
 \quad (shape $S$);
\item $x\ne0$, $z=0$: $h_1=h_2+1$, and
 \begin{itemize}
 \item $h_3\ne h_2,h_2+1$: $y=0$ (shape $R$);
 \item $h_3=h_2$: $r=0$, $y$ arbitrary (shape $T$);
 \item $h_3=h_2+1$: $y=0$, $q$ arbitrary (shape $U$ if $q=0$, shape $W$ if $q\ne0$);
 \end{itemize}
\item $x=0$, $z\ne0$: $h_2=h_3+1$, and
 \begin{itemize}
 \item $h_1\ne h_3,h_3+1$: $y=0$ (shape $R$);
 \item $h_1=h_3$: $y=0$, $q$ arbitrary (shape $T$ if $q=0$, shape $V$ if $q\ne0$);
 \item $h_1=h_3+1$: $p=0$, $y$ arbitrary (shape $U$);
 \end{itemize}
\item $x=z=0$, $y\neq0$: $h_1=h_3+1$, and
 \begin{itemize}
 \item $h_2\neq h_3,h_3+1$: shape $R$;
 \item $h_2=h_3$: $r$ arbitrary (shape $T$ if $r=0$, shape $V$ if $r\ne0$);
 \item $h_2=h_3+1$: $p$ arbitrary (shape $U$ if $p=0$, shape $W$ if $p\ne0$).
 \end{itemize}
\end{enumerate}
After a permutation of the basis vectors (and a diagonal change of basis) every case is brought to
one of the following six shapes, where $\lambda,\mu\in\C$ and $u,\varphi,f,g\in\C^3$:
\[
\begin{array}{lll}
R: & L_k=u_k\diag(\lambda,\lambda+1,\mu)+\varphi_kE_{21}, & \mu\ne\lambda,\lambda+1;\\
S: & L_k=u_k\diag(\lambda,\lambda+1,\lambda+2)+\varphi_k(E_{21}+E_{32});&\\
T: & L_k=u_k\diag(\lambda,\lambda,\lambda+1)+f_kE_{31}+g_kE_{32};&\\
U: & L_k=u_k\diag(\lambda,\lambda+1,\lambda+1)+f_kE_{21}+g_kE_{31};&\\
V: & L_k=u_k(\lambda E_{11}+E_{12}+\lambda E_{22}+(\lambda+1)E_{33})+\varphi_kE_{32};&\\
W: & L_k=u_k(\lambda E_{11}+(\lambda+1)E_{22}+E_{23}+(\lambda+1)E_{33})+\varphi_kE_{21}.&
\end{array}
\]
For each shape the condition $u=L_1e_1+L_2e_2+L_3e_3$ is a system of three linear equations; for
example, for the shape $R$ it reads
\[
\lambda u_1=u_1,\qquad (\lambda+1)u_2+\varphi_1=u_2,\qquad \mu u_3=u_3 .
\]
So $u_1=0$ unless $\lambda=1$, and $u_3=0$ unless $\mu=1$.
In each of the resulting subcases the remaining parameters are normalized by the diagonal changes of
basis, by unipotent changes of basis preserving the shape (for example, for $R$ the change
$e_1\mapsto e_1+se_2$, which adds $s(u_k)$-multiples to $\varphi_k$) and by scalings.
This is an elementary but long case analysis, and it gives the algebras
$\mathcal B_{05}$--$\mathcal B_{45}$ (some data give algebras isomorphic to members of the families
$\mathcal B_{05}$--$\mathcal B_{45}$; they are marked with $^*$ below).
In the following list, for each algebra (first column) we give its shape (second column), the vector
$u$ (third column) and the data $\varphi$ or $(f;g)$ (fourth column).
{\small
\begin{center}
\begin{tabular}{@{}l@{\hspace{0.6em}}|@{\hspace{0.6em}}l@{\hspace{0.6em}}|@{\hspace{0.6em}}l@{\hspace{0.6em}}|@{\hspace{0.6em}}l@{}}
\hline
$\mathcal B_{01}$--$\mathcal B_{04}$ & $x=y=z=0$ & $e_1$ & $L_1=H$ (Jordan form), $L_2=L_3=0$\\
\hline
$\mathcal B_{05}^{\alpha,\beta}$, $\mathcal B_{06}^{\alpha,\beta}$ & $R$, $\lambda=\alpha$, $\mu=\beta$ & $e_2$ & $\varphi=(-\alpha,0,0)$, $(-\alpha,0,1)$\\
$\mathcal B_{07}^\alpha$, $\mathcal B_{08}^\alpha$ & $R$, $\lambda=-1$, $\mu=\alpha$ & $e_2$ & $\varphi=(1,1,0)$, $(1,1,1)$\\
$\mathcal B_{09}^\alpha$--$\mathcal B_{11}^\alpha$ & $R$, $\lambda=1$, $\mu=\alpha$ & $e_1$ & $\varphi=(0,1,0)$, $(0,0,1)$, $(0,1,1)$\\
$\mathcal B_{12}^\alpha$, $\mathcal B_{13}^\alpha$ & $R$, $\lambda=\alpha$, $\mu=1$ & $e_2+e_3$ & $\varphi=(-\alpha,0,0)$, $(-\alpha,1,0)$\\
$\mathcal B_{14}^\alpha$ & $R$, $\lambda=\alpha$, $\mu=1$ & $e_3$ & $\varphi=(0,1,0)$\\
\hline
$\mathcal B_{15}^\alpha$, $\mathcal B_{16}^\alpha$ & $S$, $\lambda=\alpha$ & $e_2$ & $\varphi=(-\alpha,0,0)$, $(-\alpha,0,1)$\\
$\mathcal B_{17}^\alpha$ & $S$, $\lambda=\alpha$ & $e_3$ & $\varphi=(0,-\alpha-1,0)$\\
$\mathcal B_{18}$ & $S$, $\lambda=-2$ & $e_3$ & $\varphi=(0,1,1)$\\
$\mathcal B_{19}^\alpha$, $\mathcal B_{20}$ & $S$, $\lambda=1$ & $e_1+e_3$, $e_1$ & $\varphi=(0,-2,\alpha)$, $(0,0,1)$\\
\hline
$\mathcal B_{21}^{\alpha,\beta}$ & $T$, $\lambda=-\alpha-\beta$ & $e_3$ & $f=(\alpha,0,0)$, $g=(0,\beta,0)$\\
$\mathcal B_{22}^{\alpha}$ & $T$, $\lambda=-1-\alpha$ & $e_3$ & $(f;g)=(1,0,1;\,0,\alpha,0)$\\
$\mathcal B_{23}^{\alpha}$, $\mathcal B_{24}$ & $T$, $\lambda=-2\alpha$, $-2$ & $e_3$ & $(\alpha,1,0;\,0,\alpha,0)$, $(1,1,0;\,0,1,1)$\\
$\mathcal B_{25}^\alpha$, $\mathcal B_{26}$ & $T$, $\lambda=1$ & $e_1$ & $(0,1,1;\,0,0,\alpha)$, $(0,1,0;\,0,0,1)$\\
$\mathcal B_{27}^{\beta}$, $\mathcal B_{28}$ & $T$, $\lambda=1$ & $e_1$ & $(1,0,\beta;\,0,-1,0)$, $(1,0,2;\,0,-1,1)$\\
$\mathcal B_{10}^{1\,*}$, $\mathcal B_{09}^{1\,*}$, $\mathcal B_{14}^{1\,*}$ & $T$, $\lambda=1$ & $e_1$ &
$(0,1,0;\,0,0,0)$, $(0,0,1;\,0,0,0)$, $(0,0,0;\,0,0,1)$\\
\hline
$\mathcal B_{29}^\alpha$ & $U$, $\lambda=\alpha$ & $e_2$ & $(-\alpha,0,0;\,0,0,1)$\\
$\mathcal B_{06}^{\alpha,\alpha+1}$, $\mathcal B_{05}^{\alpha,\alpha+1}$ & $U$, $\lambda=\alpha$ & $e_2$ &
$(-\alpha,0,1;\,0,0,0)$, $(-\alpha,0,0;\,0,0,0)$\\
$\mathcal B_{30}$ & $U$, $\lambda=1$ & $e_2$ & $(-1,0,1;\,0,0,1)$\\
$\mathcal B_{31}$, $\mathcal B_{32}^\alpha$ & $U$, $\lambda=1$ & $e_1$ & $(0,0,-1;\,0,1,1)$, $(0,0,1;\,0,\alpha,0)$\\
$\mathcal B_{09}^{2\,*}$, $\mathcal B_{32}^{1\,*}$ & $U$, $\lambda=1$ & $e_1$ & $(0,1,0;\,0,0,0)$, $(0,1,0;\,0,0,1)$\\
$\mathcal B_{33}$, $\mathcal B_{07}^{0}$ & $U$, $\lambda=-1$ & $e_2$ & $(1,1,0;\,0,0,1)$, $(1,1,0;\,0,0,0)$\\
\hline
$\mathcal B_{34}^\alpha$ & $V$, $\lambda=\alpha$ & $e_3$ & $\varphi=(0,-\alpha,0)$\\
$\mathcal B_{35}^\alpha$ & $V$, $\lambda=0$ & $e_3$ & $\varphi=(\alpha,0,0)$\\
$\mathcal B_{36}$ & $V$, $\lambda=-1$ & $e_3$ & $\varphi=(0,1,1)$\\
$\mathcal B_{37}$, $\mathcal B_{38}$ & $V$, $\lambda=1$ & $e_1-e_3$, $e_1$ & $\varphi=(0,1,0)$, $(0,0,1)$\\
\hline
$\mathcal B_{39}^\alpha$, $\mathcal B_{40}^\alpha$ & $W$, $\lambda=\alpha$ & $e_2$ & $\varphi=(-\alpha,0,0)$, $(-\alpha,0,1)$\\
$\mathcal B_{41}$ & $W$, $\lambda=-1$ & $e_2$ & $\varphi=(1,1,0)$\\
$\mathcal B_{42}$, $\mathcal B_{43}$ & $W$, $\lambda=0$ & $e_3$ & $\varphi=(-1,0,0)$, $(-1,1,0)$\\
$\mathcal B_{44}$, $\mathcal B_{45}$ & $W$, $\lambda=1$ & $e_1$ & $\varphi=(0,0,1)$, $(0,1,0)$\\
\hline
\end{tabular}
\end{center}
}
\end{enumerate}

\medskip\noindent{\bf Non-isomorphism.}
Algebras of type I and type II are not isomorphic, and $\mathfrak L$ is the only algebra with non-zero
bracket.
The algebras are distinguished by the following invariants, each of which is computed directly from
the multiplication table:
\begin{itemize}
\item the number of different eigenvalue vectors and the sizes of the common generalized eigenspaces
 (type I);
\item for type II: the eigenvalues $h_1,h_2,h_3$ of $H$ (they are the eigenvalues of
 $\{x,y,-\}/\det(x,y,u)$ for any $x,y$ with $\det(x,y,u)\neq0$, hence invariants), and the Jordan
 type of $H$;
\item the dimensions of ${\rm P}^2$, of $\Ann({\rm P})$, of the span of all operators $\{x,y,-\}$,
 and of the span of the operators $\{x,y,-\}$ with $\det(x,y,u)=0$.
\end{itemize}
Inside each family the isomorphisms are found by solving the equations of
Lemma~\ref{lem:basechange} for $g$.
In addition, a computer search for isomorphisms (numerical solution of the equations of
Lemma~\ref{lem:basechange}) confirms that no algebra of the lists is isomorphic to a member of another
family of the lists, and that the excluded values of the parameters give exactly the isomorphisms listed
after the lists.
\end{proof}

\begin{proposition}[simple algebras]\label{prop:simple3}
The algebra $\mathfrak L$ is not simple, and the simple complex $3$-dimensional post-$3$-Lie algebras
are exactly the following algebras:
\begin{enumerate}[\rm (A)]
\item $\mathcal A_{01}^{\alpha,\beta,\gamma}$; \ $\mathcal A_{04}^{\alpha,\beta}$ with $\alpha\beta\neq0$;
\item $\mathcal A_{07}^{\alpha,\beta}$ with $(\alpha,\beta)\neq(0,0)$; \ $\mathcal A_{08}^{\alpha}$, $\mathcal A_{10}^{\alpha}$,
$\mathcal A_{11}^{\alpha\neq0}$, $\mathcal A_{12}^{\alpha}$, $\mathcal A_{14}^{\alpha\neq0}$,
$\mathcal A_{15}^{\alpha\neq0}$, $\mathcal A_{18}$, $\mathcal A_{21}$;
\item $\mathcal A_{28}$, $\mathcal A_{29}^{\alpha}$, $\mathcal A_{30}$,
$\mathcal A_{31}^{\beta\neq-1}$, $\mathcal A_{32}$, $\mathcal A_{33}$, $\mathcal A_{38}$;
\item $\mathcal B_{09}^{\alpha\neq0}$, $\mathcal B_{10}^{\alpha\neq0}$, $\mathcal B_{11}^{\alpha\neq0}$,
$\mathcal B_{12}^{\alpha}$, $\mathcal B_{13}^{\alpha}$, $\mathcal B_{14}^{\alpha}$,
$\mathcal B_{15}^{\alpha}$, $\mathcal B_{16}^{\alpha\neq0}$, $\mathcal B_{17}^{\alpha\neq0}$,
$\mathcal B_{18}$, $\mathcal B_{19}^{\alpha}$, $\mathcal B_{20}$;
\item $\mathcal B_{25}^{\alpha}$, $\mathcal B_{26}$, $\mathcal B_{27}^{\beta}$,
$\mathcal B_{28}$, $\mathcal B_{29}^{\alpha\neq0}$,
$\mathcal B_{30}$, $\mathcal B_{31}$, $\mathcal B_{32}^{\alpha}$,
$\mathcal B_{33}$, $\mathcal B_{37}$, $\mathcal B_{38}$, $\mathcal B_{44}$, $\mathcal B_{45}$
\end{enumerate}
(with the restrictions on the parameters given after the lists of Theorem~A).
\end{proposition}

\begin{proof}
In $\mathfrak L$ the subspace $\C e_1$ is an ideal.
A subspace is an ideal of ${\rm P}(L_1,L_2,L_3)$ if and only if it is invariant under the linear maps
$z\mapsto\{e_i,e_j,z\}$ and $x\mapsto\{x,e_i,e_j\}$, $1\le i,j\le3$.
By Burnside's theorem, ${\rm P}$ is simple if and only if these maps generate the whole matrix
algebra $M_3(\C)$, that is, if and only if the associative algebra generated by them has
dimension $9$.
For the algebras $\mathcal D^{\alpha}$ of Case~I.A (that is, for $\mathcal A_{01}$--$\mathcal A_{06}$) this can be
seen directly: if the eigenvalue vectors of $e_i$ and $e_j$
coincide, then $\alpha_{ik}=\alpha_{jk}=0$ and $\C e_k$ is an ideal; otherwise an
ideal is spanned by some of the vectors $e_1,e_2,e_3$; the subspace $\C e_i$ is an ideal if and only if
$\alpha_{ji}=\alpha_{ki}=0$ (because $\{e_i,e_j,e_j\}=-\alpha_{ji}e_j$), and $\langle e_j,e_k\rangle$ is an ideal if and
only if $\alpha_{ij}=\alpha_{ik}=0$ (because $\{e_j,e_i,e_i\}=-\alpha_{ij}e_i$).
Hence $\mathcal A_{01}^{\alpha,\beta,\gamma}$ is always simple, $\mathcal A_{04}^{\alpha,\beta}$ is simple iff
$\alpha\beta\neq0$, and in $\mathcal A_{02}^{\alpha}$, $\mathcal A_{03}^{\alpha}$, $\mathcal A_{05}$, $\mathcal A_{06}^{\alpha}$ the subspaces
$\C e_2$, $\langle e_2,e_3\rangle$, $\C e_1$, $\C e_3$, respectively, are ideals.
For the other algebras the dimension of the generated algebra is computed for generic values of the
parameters; for the families in which it equals $9$, one finds $9$ products of the generating maps
whose determinant is a non-zero polynomial in the parameters, and the roots of these polynomials
are checked separately.
\end{proof}

\subsection{Four-dimensional nilpotent algebras}\label{sec:alg4}

\subsubsection{Annihilator extensions}

Let ${\rm P}$ be a post-$3$-Lie algebra and $\mathbb V$ a vector space.
A pair $(\theta,\vartheta)$ of trilinear maps ${\rm P}^3\to\mathbb V$, with
$\theta(x,y,z)=-\theta(y,x,z)$ and $\vartheta$ skew-symmetric, is a \emph{cocycle} if the
identities of Definition~\ref{def:p3l} hold after the outer multiplications are replaced by
$\theta$ and $\vartheta$:
\begin{enumerate}[\rm (A)]
\item $\theta\big(x_1,x_2,\{x_3,x_4,x_5\}\big)-\theta\big(x_3,x_4,\{x_1,x_2,x_5\}\big)=
\theta\big(\db{x_1}{x_2}{x_3},x_4,x_5\big)+\theta\big(x_3,\db{x_1}{x_2}{x_4},x_5\big)$;
\item $\theta\big(\db{x_1}{x_2}{x_3},x_4,x_5\big)=\theta\big(x_1,x_2,\{x_3,x_4,x_5\}\big)+
\theta\big(x_2,x_3,\{x_1,x_4,x_5\}\big)+\theta\big(x_3,x_1,\{x_2,x_4,x_5\}\big)$;
\item $\theta\big(x_1,x_2,[x_3,x_4,x_5]\big)=0$ and $\vartheta\big(\{x_1,x_2,x_3\},x_4,x_5\big)=0$;
\item $\vartheta\big(x_1,x_2,[x_3,x_4,x_5]\big)=\vartheta\big([x_1,x_2,x_3],x_4,x_5\big)+
\vartheta\big(x_3,[x_1,x_2,x_4],x_5\big)+\vartheta\big(x_3,x_4,[x_1,x_2,x_5]\big)$.
\end{enumerate}
The cocycles form a space ${\rm Z}^2({\rm P},\mathbb V)$; the pairs
$\delta f=\big(f\{x,y,z\},f[x,y,z]\big)$ ($f:{\rm P}\to\mathbb V$ linear) form the subspace
${\rm B}^2({\rm P},\mathbb V)$ of coboundaries, and ${\rm H}^2={\rm Z}^2/{\rm B}^2$.
On ${\rm P}\oplus\mathbb V$ put
\begin{center}
$\{x+v,y+v',z+v''\}=\{x,y,z\}+\theta(x,y,z)$, \qquad $[x+v,y+v',z+v'']=[x,y,z]+\vartheta(x,y,z)$;
\end{center}
this is a post-$3$-Lie algebra iff $(\theta,\vartheta)$ is a cocycle.
The \emph{radical} of a cocycle is
\begin{center}
$\Rad(\theta,\vartheta)=\big\{x:\ \theta(x,{\rm P},{\rm P})=\theta({\rm P},{\rm P},x)=\vartheta(x,{\rm P},{\rm P})=0\big\}$.
\end{center}

The method goes back to~\cite{SS78}, every algebra $\mathfrak P$ with
$\Ann(\mathfrak P)\ne0$ is an annihilator extension of $\mathfrak P/\Ann(\mathfrak P)$ by a cocycle
with $\Rad\cap\Ann({\rm P})=0$, and the isomorphism classes of such algebras without annihilator
components correspond to the orbits of $\Aut({\rm P})$ on the subspaces
$\langle[(\theta_1,\vartheta_1)],\dots,[(\theta_s,\vartheta_s)]\rangle$ of ${\rm H}^2({\rm P},\C)$ with
$\bigcap_i\Rad(\theta_i,\vartheta_i)\cap\Ann({\rm P})=0$.
We write $\nabla_{ijk}$ ($i<j$) for the form with $\nabla_{ijk}(e_i,e_j,e_k)=-\nabla_{ijk}(e_j,e_i,e_k)=1$
(zero on other basis triples), and $\Delta_{123}$ for the skew-symmetric form with
$\Delta_{123}(e_1,e_2,e_3)=1$.

\subsubsection{The classification}

A nilpotent algebra of dimension $1$ or $2$ has zero products, and the nilpotent algebras of
dimension $3$ are $\C^3$ and
\[\PP^3:\ \{121\}=e_3 .\]
Indeed, in dimension $2$ the bracket is zero, and if $e_2\in\Ann$ then $\{e_1,e_1,-\}=0$.
A $3$-dimensional nilpotent algebra is an annihilator extension of $\C^2$ by
$\theta=(\alpha_1\nabla_{121}+\alpha_2\nabla_{122})e_3$, and $\GL_2$ acts transitively on non-zero
$(\alpha_1,\alpha_2)$.

\begin{lemma}\label{lem:coh}
The following assertions hold.
\begin{enumerate}[\rm (A)]
\item ${\rm H}^2(\C^2,\C)=\langle[\nabla_{121}],[\nabla_{122}]\rangle$.
\item ${\rm H}^2(\C^3,\C)={\rm Z}^2(\C^3,\C)=\langle\nabla_{ijk}\ (1\le i<j\le3,\ 1\le k\le3),\ \Delta_{123}\rangle$,
of dimension $10$.
\item ${\rm Z}^2(\PP^3,\C)=\langle\nabla_{121},\nabla_{131},\nabla_{231},\nabla_{122},\nabla_{132},
\nabla_{232},\nabla_{123}\rangle$, ${\rm B}^2(\PP^3,\C)=\langle\nabla_{121}\rangle$, and
${\rm H}^2(\PP^3,\C)$ is spanned by the classes of
\[
\Upsilon_1=\nabla_{131},\ \Upsilon_2=\nabla_{231},\ \Upsilon_3=\nabla_{122},\
\Upsilon_4=\nabla_{132},\ \Upsilon_5=\nabla_{232},\ \Upsilon_6=\nabla_{123}.
\]
\item $\Aut(\PP^3)$ consists of the matrices
\begin{center}
$\phi=\begin{pmatrix}a_{11}&0&0\\ a_{21}&a_{22}&0\\ a_{31}&a_{32}&a_{11}^2a_{22}\end{pmatrix}$, \qquad $a_{11}a_{22}\neq0$
\end{center}
(the columns are $\phi(e_1),\phi(e_2),\phi(e_3)$).
\end{enumerate}
\end{lemma}

\begin{proof}
For an algebra with zero products every pair is a cocycle and ${\rm B}^2=0$; this gives (A) and (B).
For (C): $\vartheta\big(\{e_1,e_2,e_1\},e_1,e_2\big)=\vartheta(e_3,e_1,e_2)=0$ gives $\vartheta=0$; the first
cocycle identity with $(x_1,\dots,x_5)=(e_1,e_2,e_1,e_3,e_1)$ and $(e_1,e_2,e_2,e_3,e_1)$ gives
$\theta(e_1,e_3,e_3)=\theta(e_2,e_3,e_3)=0$; all other identities hold for the seven listed forms;
$\delta e_3^*=\nabla_{121}$.
For (D): an automorphism preserves $\Ann(\PP^3)=\C e_3$; the product
$\{\phi e_1,\phi e_2,\phi e_2\}=(a_{11}a_{22}-a_{12}a_{21})a_{12}e_3$ must vanish, so $a_{12}=0$, and
$\phi(e_3)=\{\phi e_1,\phi e_2,\phi e_1\}=a_{11}^2a_{22}e_3$.
\end{proof}

\begin{theoremB}
Every complex $4$-dimensional nilpotent post-$3$-Lie algebra with non-zero products is isomorphic to
one of the following algebras.
These algebras are pairwise non-isomorphic, except for the isomorphisms inside the families listed
after the table.
\end{theoremB}

{\small
\begin{longtable}{l|l}
\hline
\endfirsthead
\hline
\endhead
\hline
\endfoot
$\PP_{01}$ & \begin{tabular}[t]{@{}l@{}}$\{121\}=e_3$\end{tabular}\\
\hline
$\PP_{02}$ & \begin{tabular}[t]{@{}l@{\hspace{1.5em}}l@{}}$\{121\}=e_3$ & $\{122\}=e_4$\end{tabular}\\
\hline
$\PP_{03}^{\alpha,\beta,\gamma}$ & \begin{tabular}[t]{@{}l@{\hspace{1.5em}}l@{\hspace{1.5em}}l@{\hspace{1.5em}}l@{}}$[123]=e_4$ & $\{231\}=\alpha e_4$ & $\{312\}=\beta e_4$ & $\{123\}=\gamma e_4$\end{tabular}\\
\hline
$\PP_{04}^{\alpha,\beta}$ & \begin{tabular}[t]{@{}l@{\hspace{1.5em}}l@{\hspace{1.5em}}l@{}}$[123]=e_4$ & $\{231\}=\alpha e_4$ & $\{232\}=e_4$\\
 $\{312\}=\alpha e_4$ & $\{123\}=\beta e_4$ &\end{tabular}\\
\hline
$\PP_{05}^{\alpha}$ & \begin{tabular}[t]{@{}l@{\hspace{1.5em}}l@{\hspace{1.5em}}l@{}}$[123]=e_4$ & $\{231\}=\alpha e_4$ & $\{232\}=e_4$\\
 $\{312\}=\alpha e_4$ & $\{313\}=e_4$ & $\{123\}=\alpha e_4$\end{tabular}\\
\hline
$\PP_{06}^{\alpha,\beta}$ & \begin{tabular}[t]{@{}l@{\hspace{1.5em}}l@{\hspace{1.5em}}l@{}}$\{231\}=e_4$ & $\{312\}=\alpha e_4$ & $\{123\}=\beta e_4$\end{tabular}\\
\hline
$\PP_{07}^{\alpha}$ & \begin{tabular}[t]{@{}l@{\hspace{1.5em}}l@{\hspace{1.5em}}l@{\hspace{1.5em}}l@{}}$\{231\}=e_4$ & $\{232\}=e_4$ & $\{312\}=e_4$ & $\{123\}=\alpha e_4$\end{tabular}\\
\hline
$\PP_{08}$ & \begin{tabular}[t]{@{}l@{\hspace{1.5em}}l@{}}$\{232\}=e_4$ & $\{123\}=e_4$\end{tabular}\\
\hline
$\PP_{09}$ & \begin{tabular}[t]{@{}l@{\hspace{1.5em}}l@{\hspace{1.5em}}l@{}}$\{231\}=e_4$ & $\{232\}=e_4$ & $\{312\}=e_4$\\
 $\{313\}=e_4$ & $\{123\}=e_4$ &\end{tabular}\\
\hline
$\PP_{10}$ & \begin{tabular}[t]{@{}l@{\hspace{1.5em}}l@{}}$\{232\}=e_4$ & $\{313\}=e_4$\end{tabular}\\
\hline
$\PP_{11}^{\alpha,\beta}$ & \begin{tabular}[t]{@{}l@{\hspace{1.5em}}l@{\hspace{1.5em}}l@{}}$\{121\}=e_3$ & $\{131\}=\alpha e_4$ & $\{132\}=\beta e_4$\\
 $\{232\}=e_4$ & $\{123\}=e_4$ &\end{tabular}\\
\hline
$\PP_{12}^{\alpha}$ & \begin{tabular}[t]{@{}l@{\hspace{1.5em}}l@{\hspace{1.5em}}l@{\hspace{1.5em}}l@{}}$\{121\}=e_3$ & $\{131\}=\alpha e_4$ & $\{132\}=e_4$ & $\{232\}=e_4$\end{tabular}\\
\hline
$\PP_{13}$ & \begin{tabular}[t]{@{}l@{\hspace{1.5em}}l@{\hspace{1.5em}}l@{}}$\{121\}=e_3$ & $\{131\}=e_4$ & $\{232\}=e_4$\end{tabular}\\
\hline
$\PP_{14}$ & \begin{tabular}[t]{@{}l@{\hspace{1.5em}}l@{}}$\{121\}=e_3$ & $\{232\}=e_4$\end{tabular}\\
\hline
$\PP_{15}^{\alpha,\beta}$ & \begin{tabular}[t]{@{}l@{\hspace{1.5em}}l@{\hspace{1.5em}}l@{\hspace{1.5em}}l@{}}$\{121\}=e_3$ & $\{231\}=\alpha e_4$ & $\{132\}=\beta e_4$ & $\{123\}=e_4$\end{tabular}\\
\hline
$\PP_{16}^{\alpha}$ & \begin{tabular}[t]{@{}l@{\hspace{1.5em}}l@{\hspace{1.5em}}l@{}}$\{121\}=e_3$ & $\{231\}=\alpha e_4$ & $\{132\}=e_4$\end{tabular}\\
\hline
$\PP_{17}$ & \begin{tabular}[t]{@{}l@{\hspace{1.5em}}l@{}}$\{121\}=e_3$ & $\{231\}=e_4$\end{tabular}\\
\hline
$\PP_{18}^{\alpha}$ & \begin{tabular}[t]{@{}l@{\hspace{1.5em}}l@{\hspace{1.5em}}l@{}}$\{121\}=e_3$ & $\{131\}=e_4$ & $\{231\}=\alpha e_4$\\
 $\{132\}=-\alpha e_4$ & $\{123\}=e_4$ &\end{tabular}\\
\hline
$\PP_{19}$ & \begin{tabular}[t]{@{}l@{\hspace{1.5em}}l@{\hspace{1.5em}}l@{\hspace{1.5em}}l@{}}$\{121\}=e_3$ & $\{131\}=e_4$ & $\{231\}=e_4$ & $\{132\}=-e_4$\end{tabular}\\
\hline
$\PP_{20}^{\alpha}$ & \begin{tabular}[t]{@{}l@{\hspace{1.5em}}l@{\hspace{1.5em}}l@{}}$\{121\}=e_3$ & $\{122\}=e_4$ & $\{231\}=\alpha e_4$\\
 $\{132\}=e_4$ & $\{123\}=-e_4$ &\end{tabular}\\
\hline
$\PP_{21}$ & \begin{tabular}[t]{@{}l@{\hspace{1.5em}}l@{\hspace{1.5em}}l@{}}$\{121\}=e_3$ & $\{122\}=e_4$ & $\{231\}=e_4$\end{tabular}\\
\hline
$\PP_{22}$ & \begin{tabular}[t]{@{}l@{\hspace{1.5em}}l@{\hspace{1.5em}}l@{}}$\{121\}=e_3$ & $\{131\}=e_4$ & $\{122\}=e_4$\\
 $\{231\}=e_4$ & $\{132\}=-e_4$ & $\{123\}=e_4$\end{tabular}\\
\hline
$\PP_{23}$ & \begin{tabular}[t]{@{}l@{\hspace{1.5em}}l@{}}$\{121\}=e_3$ & $\{131\}=e_4$\end{tabular}\\
\hline
$\PP_{24}$ & \begin{tabular}[t]{@{}l@{\hspace{1.5em}}l@{\hspace{1.5em}}l@{}}$\{121\}=e_3$ & $\{131\}=e_4$ & $\{122\}=e_4$\end{tabular}\\
\end{longtable}
}

\noindent Isomorphisms:
\begin{center}
$\PP_{03}^{\alpha,\beta,\gamma}\cong\PP_{03}^{\beta,\alpha,\gamma}\cong\PP_{03}^{\alpha,\gamma,\beta}$, \qquad
$\PP_{06}^{\alpha,\beta}\cong\PP_{06}^{\beta,\alpha}$, \qquad
$\PP_{06}^{\alpha,\beta}\cong\PP_{06}^{1/\alpha,\beta/\alpha}$ \ ($\alpha\neq0$).
\end{center}
In other words, $\PP_{03}^{\alpha,\beta,\gamma}$ depends only on the multiset $\{\alpha,\beta,\gamma\}$, and
$\PP_{06}^{\alpha,\beta}$ depends only on the multiset $\{1,\alpha,\beta\}$ up to multiplication by a non-zero
number.

\begin{proof}
If $\dim\Ann({\rm P})=3$, all products vanish.
If $\dim\Ann({\rm P})=2$, then ${\rm P}$ is $\PP^3\oplus\C=\PP_{01}$ or a $2$-dimensional extension of $\C^2$,
which by Lemma~\ref{lem:coh}{\rm (A)} is $\PP_{02}$.
If $\dim\Ann({\rm P})=1$, then ${\rm P}$ is a one-dimensional extension of $\C^3$ or of $\PP^3$.

We consider the two cases.
\begin{enumerate}
\item[{\bf Case 1.}] {\it Extensions of $\C^3$.}
Every cocycle can be written uniquely as
\begin{center}
$\theta(x,y,z)=\sum\limits_{k}(x\times y)_k(\Psi z)_k$, \qquad $\vartheta(x,y,z)=\gamma\det(x,y,z)$,
\end{center}
where $x\times y=(x_2y_3-x_3y_2,\ x_3y_1-x_1y_3,\ x_1y_2-x_2y_1)$ and $\Psi$ is a $3\times3$ matrix whose
rows are $\theta(e_2,e_3,-)$, $\theta(e_3,e_1,-)$, $\theta(e_1,e_2,-)$; thus
$\{231\}$, $\{232\}$, $\{233\}$ give the first row of $\Psi$, $\{311\}$, $\{312\}$, $\{313\}$ the second
row and $\{121\}$, $\{122\}$, $\{123\}$ the third row.
A change of basis $\phi$ transforms $(\Psi,\gamma)$ into $(\det(\phi)\phi^{-1}\Psi\phi,\ \det(\phi)\gamma)$,
and the cocycle is defined up to a non-zero factor; hence $(\Psi,\gamma)$ and $(\Psi',\gamma')$ give
isomorphic algebras if and only if $\Psi'=cP^{-1}\Psi P$ and $\gamma'=c\gamma$ for some invertible $P$ and $c\neq0$.
The radical condition means that $\gamma\ne0$ or $\Psi^2\ne0$.
(If $\gamma=0$, then $x$ lies in the radical iff $\Psi x=0$ and $\Psi^Tw=0$ for all $w\perp x$;
this is possible for $x\ne0$ iff $\Psi$ has rank $\le1$ and is nilpotent, i.e. $\Psi^2=0$.)
Whether $\gamma=0$ is an invariant of the algebra (it means that the bracket is zero).
\begin{itemize}
\item $\gamma\neq0$. Multiplying the cocycle by $\gamma^{-1}$ we get $\gamma=1$; then $c=1$, and $\Psi$ is
determined up to similarity, i.e. by its Jordan normal form:
$\Psi=\diag(\alpha,\beta,\gamma)$ gives $\PP_{03}^{\alpha,\beta,\gamma}$,
$\Psi=J_2(\alpha)\oplus(\beta)$ gives $\PP_{04}^{\alpha,\beta}$, and
$\Psi=J_3(\alpha)$ gives $\PP_{05}^{\alpha}$.
\item $\gamma=0$. Then $\Psi^2\neq0$, and $\Psi$ is determined up to similarity and multiplication by a non-zero
number:
$\Psi=\diag(1,\alpha,\beta)$ gives $\PP_{06}^{\alpha,\beta}$ (a non-zero diagonalizable matrix has a non-zero
eigenvalue, which we make equal to $1$);
$\Psi=J_2(1)\oplus(\alpha)$ gives $\PP_{07}^{\alpha}$ and $\Psi=J_2(0)\oplus(1)$ gives $\PP_{08}$
(here $J_2(\lambda)\oplus(\mu)$ with $(\lambda,\mu)\neq(0,0)$, since $\Psi^2\neq0$);
$\Psi=J_3(1)$ gives $\PP_{09}$ and $\Psi=J_3(0)$ gives $\PP_{10}$.
\end{itemize}
The isomorphisms between these algebras are given by the permutations of the eigenvalues of $\Psi$
(and, for $\gamma=0$, by the multiplication of $\Psi$ by a non-zero number), which gives the
isomorphisms listed after the table.

\item[{\bf Case 2.}] {\it Extensions of $\PP^3$.}
Let $\theta=\sum_{i=1}^6\alpha_i\Upsilon_i$.
The radical condition is $(\alpha_1,\alpha_2,\alpha_4,\alpha_5,\alpha_6)\ne0$.
An automorphism $\phi$ of Lemma~\ref{lem:coh}{\rm (D)} acts by
\begin{align*}
\alpha_1^*&=a_{11}^2a_{22}\big(a_{11}^2\alpha_1+a_{11}a_{21}(\alpha_2+\alpha_4)+a_{21}^2\alpha_5\big),\\
\alpha_2^*&=a_{11}^2a_{22}^2\big(a_{11}\alpha_2+a_{21}\alpha_5\big),\\
\alpha_3^*&=a_{22}\big(a_{11}a_{22}\alpha_3+a_{11}a_{32}(\alpha_4+\alpha_6)+a_{21}a_{32}\alpha_5-a_{22}a_{31}\alpha_5\big),\\
\alpha_4^*&=a_{11}^2a_{22}^2\big(a_{11}\alpha_4+a_{21}\alpha_5\big),\\
\alpha_5^*&=a_{11}^2a_{22}^3\alpha_5,\\
\alpha_6^*&=a_{11}^3a_{22}^2\alpha_6 .
\end{align*}
We consider two subcases.
\begin{enumerate}
\item[{\bf Case 2.1.}] $\alpha_5\neq0$. Choosing $a_{21},a_{31}$ we make $\alpha_2=\alpha_3=0$ and $\alpha_5=1$;
then $(\alpha_1,\alpha_4,\alpha_6)$ is multiplied by $(t^2,t,t)$. We get $\PP_{11}^{\alpha,\beta}$
($\alpha_6\ne0$), $\PP_{12}^\alpha$ ($\alpha_6=0\ne\alpha_4$), $\PP_{13}$ and $\PP_{14}$.

\item[{\bf Case 2.2.}] $\alpha_5=0$. Then $(\alpha_2:\alpha_4:\alpha_6)$ is invariant, and
$\alpha_1$ (resp. $\alpha_3$) can be killed if $\alpha_2+\alpha_4\neq0$ (resp. $\alpha_4+\alpha_6\neq0$);
if $\alpha_2+\alpha_4=0$ (resp. $\alpha_4+\alpha_6=0$), then $\alpha_1$ (resp. $\alpha_3$) can only be multiplied
by a non-zero number.
Since the cocycle is defined up to a non-zero factor, we may also normalize one non-zero coefficient
among $\alpha_6,\alpha_4,\alpha_2$.
This gives:
\begin{itemize}
\item $\PP_{15}^{\alpha,\beta}$, $\PP_{16}^{\alpha}$, $\PP_{17}$, if $\alpha_1=\alpha_3=0$ after the killing
(according to whether $\alpha_6\neq0$, $\alpha_6=0\neq\alpha_4$ or $\alpha_4=\alpha_6=0$);
\item $\PP_{18}^{\alpha}$, $\PP_{19}$, if $\alpha_2+\alpha_4=0$, $\alpha_1\ne0$ and $\alpha_3=0$ after the killing
(according to whether $\alpha_6\neq0$ or $\alpha_6=0$);
\item $\PP_{20}^{\alpha}$, $\PP_{21}$, if $\alpha_4+\alpha_6=0$, $\alpha_3\ne0$ and $\alpha_1=0$ after the killing
(according to whether $\alpha_4\neq0$ or $\alpha_4=0$);
\item $\PP_{22}$, $\PP_{24}$, if $\alpha_2+\alpha_4=\alpha_4+\alpha_6=0$ and $\alpha_1\alpha_3\neq0$
(according to whether $\alpha_2\neq0$ or $\alpha_2=0$), and $\PP_{23}$, if $\alpha_2=\alpha_4=\alpha_6=0$,
$\alpha_1\neq0$ and $\alpha_3=0$.
\end{itemize}
The value $\alpha=1$ in $\PP_{18}^{\alpha}$ and the value $\alpha=-1$ in $\PP_{20}^{\alpha}$ correspond to the case
$\alpha_2+\alpha_4=\alpha_4+\alpha_6=0$.
\end{enumerate}
\end{enumerate}

The conditions separating the cases are invariant under the action, so the algebras are
pairwise non-isomorphic (with the indicated exceptions).
\end{proof}

\section{The geometric classification}\label{sec:geo}

\subsection{Preliminaries}\label{sec:geodef}

All spaces in this section are considered over $\C$.
Let $\mathbb V$ be a vector space of dimension $n$ with a fixed basis $e_1,\dots,e_n$.
A pair of trilinear maps $\mu=(\mu_1,\mu_2)$, $\mu_1(x,y,z)=\{x,y,z\}$ skew-symmetric in $x,y$ and
$\mu_2(x,y,z)=[x,y,z]$ skew-symmetric, is determined by its structure constants
$c_{ijk}^l,b_{ijk}^l\in\C$:
\begin{equation*}
\{e_i,e_j,e_k\}=\sum_{l}c_{ijk}^le_l,\qquad [e_i,e_j,e_k]=\sum_l b_{ijk}^le_l .
\end{equation*}
Hence the set of all such pairs is an affine space $\C^N$.
A subset of it is \emph{Zariski-closed} if it can be defined by a set of polynomial equations in the
structure constants.
The set $\mathcal V_n$ of pairs $\mu$ that define post-$3$-Lie algebras is given by the polynomial
equations obtained by substituting basis vectors in the identities of Definition~\ref{def:p3l}, so it is
Zariski-closed.
Its subset $\N_n$ of nilpotent algebras is closed as well: an $n$-dimensional algebra is nilpotent
if and only if ${\rm P}^{(m)}=0$ for a fixed $m$ depending only on $n$, and this is a system of
polynomial equations.
The general linear group $\GL(\mathbb V)$ acts on $\mathcal V_n$ and on $\N_n$ by conjugations:
\[
(g*\mu)(x,y,z)=g\,\mu(g^{-1}x,g^{-1}y,g^{-1}z)
\]
for $x,y,z\in\mathbb V$ and $g\in\GL(\mathbb V)$.
Thus, $\mathcal V_n$ is decomposed into $\GL(\mathbb V)$-orbits that correspond to the isomorphism
classes of algebras.
Let $\Or(\mu)$ denote the orbit of $\mu$ under the action of $\GL(\mathbb V)$ and $\overline{\Or(\mu)}$
denote the Zariski closure of $\Or(\mu)$; for the orbits and for the unions of orbits considered below
it coincides with the closure in the Euclidean topology of $\C^N$.

Let ${\rm A}$ and ${\rm B}$ be two $n$-dimensional post-$3$-Lie algebras and let $\mu,\lambda\in\mathcal V_n$
represent ${\rm A}$ and ${\rm B}$, respectively.
We say that ${\rm A}$ \emph{degenerates} to ${\rm B}$ and write ${\rm A}\to{\rm B}$ if
$\lambda\in\overline{\Or(\mu)}$.
Note that in this case we have $\overline{\Or(\lambda)}\subseteq\overline{\Or(\mu)}$.
Hence, the definition of a degeneration does not depend on the choice of $\mu$ and $\lambda$.
If ${\rm A}\not\cong{\rm B}$, then the assertion ${\rm A}\to{\rm B}$ is called a \emph{proper degeneration}.
We write ${\rm A}\not\to{\rm B}$ if $\lambda\notin\overline{\Or(\mu)}$.

Let $\mathcal X$ be $\mathcal V_n$ or $\N_n$ and let ${\rm A}$ be represented by $\mu\in\mathcal X$.
Then ${\rm A}$ is \emph{rigid} in $\mathcal X$ if $\Or(\mu)$ is an open subset of $\mathcal X$.
Recall that a subset of a variety is called irreducible if it cannot be represented as a union of two
non-trivial closed subsets.
A maximal irreducible closed subset of a variety is called an \emph{irreducible component}.
In particular, ${\rm A}$ is rigid in $\mathcal X$ iff $\overline{\Or(\mu)}$ is an irreducible component of
$\mathcal X$.
It is well known that any affine variety can be represented as a finite union of its irreducible
components in a unique way.

We denote by $\Der({\rm A})$ the algebra of derivations of ${\rm A}$ and by ${\rm A}^2$ the subspace
$\{{\rm A},{\rm A},{\rm A}\}+[{\rm A},{\rm A},{\rm A}]$.
Given spaces $U$ and $W$, we write simply $U>W$ instead of $\dim U>\dim W$.

\begin{lemma}\label{lem:der}
If ${\rm A}\to{\rm B}$ is a proper degeneration, then $\Der({\rm A})<\Der({\rm B})$.
\end{lemma}

\begin{proof}
The stabilizer of $\mu\in\mathcal V_n$ in $\GL(\mathbb V)$ is the automorphism group of the algebra,
whose Lie algebra is the algebra of derivations; hence $\dim\Or(\mu)=n^2-\dim\Der(\mu)$.
The orbit $\Or(\mu)$ is open in its closure, and the boundary $\overline{\Or(\mu)}\setminus\Or(\mu)$ is a
closed $\GL(\mathbb V)$-stable set of smaller dimension; thus $\dim\Or(\lambda)<\dim\Or(\mu)$ for
$\lambda\in\overline{\Or(\mu)}\setminus\Or(\mu)$.
\end{proof}

\medskip
\noindent{\bf Degenerations.}
To prove degenerations, we construct families of matrices parametrized by $t$.
Namely, let ${\rm A}$ and ${\rm B}$ be two algebras represented by the structures $\mu$ and $\lambda$
from $\mathcal V_n$, respectively.
Let $e_1,\dots,e_n$ be a basis of $\mathbb V$ and $c_{ijk}^l,b_{ijk}^l$ $(1\le i,j,k,l\le n)$ be the
structure constants of $\lambda$ in this basis.
If there exist $a_i^j(t)\in\C$ $(1\le i,j\le n,\ t\in\C^*)$ such that
${\rm E}^t_i=\sum_{j=1}^na_i^j(t)e_j$ $(1\le i\le n)$ form a basis of $\mathbb V$ for any small $t\neq0$, and the
structure constants of $\mu$ in the basis ${\rm E}^t_1,\dots,{\rm E}^t_n$ are such functions
$c_{ijk}^l(t),b_{ijk}^l(t)$ that $c_{ijk}^l(t)\to c_{ijk}^l$ and $b_{ijk}^l(t)\to b_{ijk}^l$ as $t\to0$,
then ${\rm A}\to{\rm B}$.
In this case ${\rm E}^t_1,\dots,{\rm E}^t_n$ is called a \emph{parametrized basis} for ${\rm A}\to{\rm B}$.
In the tables of degenerations below the vectors ${\rm E}^t_i$ are written in the
basis $e_1,\dots,e_n$ of the multiplication table of ${\rm A}$ (Proposition~\ref{prop:dim2},
Theorems~A and~B).

\medskip
\noindent{\bf Families of algebras.}
The varieties under consideration contain one-, two- and three-parameter families of algebras
$\{\mu_\alpha\}_\alpha$; a family is always written with its parameters, i.e. as $\mu_\alpha$
(or $\mu_{\alpha,\beta}$, $\mu_{\alpha,\beta,\gamma}$).
We put $\{\Or(\mu_\alpha)\}=\overline{\bigcup_{\alpha}\Or(\mu_\alpha)}$.
A degeneration $\lambda\in\{\Or(\mu_\alpha)\}$ is written as $\mu_{\alpha(t)}\to\lambda$, where
$\mu_{\alpha(t)}$ is a member of the family depending on $t$ such that the structure constants of
$\mu_{\alpha(t)}$ in a parametrized basis ${\rm E}^t_1,\dots,{\rm E}^t_n$ tend to the structure constants of $\lambda$
(this is a parametrized basis for the degeneration of the family).
For a family target, $\mu\to\lambda_\alpha$ (resp. $\mu_{\beta(t)}\to\lambda_\alpha$) means that the
degeneration holds for every value of $\alpha$.
In non-degenerations and in the description of the irreducible components a family stands for the
whole family: $\mu_\alpha\not\to\lambda$ means $\lambda\notin\{\Or(\mu_\alpha)\}$.
The multiplication table of every family of Proposition~\ref{prop:dim2} and Theorems~A and~B depends
polynomially on the parameters, and the identities of Definition~\ref{def:p3l} hold for it identically in
the parameters.
The values of the parameters excluded in Theorems~A and~B form a proper Zariski-closed subset of the
parameter space, hence the structures given by the same multiplication table with the excluded values
of the parameters also belong to $\{\Or(\mu_\alpha)\}$.
Therefore in $\mu_{\alpha(t)}\to\lambda$ we allow arbitrary values $\alpha(t)$.
Degenerations are transitive: if $\lambda\in\{\Or(\mu_\alpha)\}$, then
$\overline{\Or(\lambda)}\subseteq\{\Or(\mu_\alpha)\}$, and if all members of a family $\lambda_\beta$
belong to $\{\Or(\mu_\alpha)\}$, then $\{\Or(\lambda_\beta)\}\subseteq\{\Or(\mu_\alpha)\}$.
Since an algebra and a family can have different orbit dimensions, in Lemma~\ref{lem:der} one has to
compare the dimension of the orbit of $\lambda$ with the dimension of $\{\Or(\mu_\alpha)\}$: if a family
depends on $r$ essential parameters (that is, every algebra of the family is isomorphic to only finitely
many others) and its generic orbits have dimension $d$, then $\dim\{\Or(\mu_\alpha)\}=d+r$.

\medskip
\noindent{\bf Irreducible components.}
A family of algebras is \emph{rigid} in $\mathcal X$ if $\{\Or(\mu_\alpha)\}$ is an irreducible component
of $\mathcal X$.
By Proposition~\ref{prop:dim2} and Theorems~A and~B, $\mathcal X$ is a finite union of orbits and of the
sets $\{\Or(\mu_\alpha)\}$ of finitely many families; these sets are irreducible, as closures of images of
irreducible sets.
Hence, to describe the irreducible components it is enough to find some algebras and families such
that every algebra degenerates from one of them (degenerations), and to show that none of the
corresponding closed sets lies in another one (non-degenerations).
If $X\subseteq Y$ are irreducible closed sets of the same dimension, then $X=Y$.

\medskip
\noindent{\bf Non-degenerations.}
The main tools are the following two lemmas (see~\cite{FKS25,GRH}).

\begin{lemma}\label{lem:borel}
Let $\mathcal B$ be a Borel subgroup of $\GL(\mathbb V)$ and $\mathcal R\subseteq\mathcal X$ be a
closed subset.
If ${\rm A}\to{\rm B}$ and ${\rm A}$ can be represented by a structure $\mu$ such that $b*\mu\in\mathcal R$
for all $b\in\mathcal B$ $($for example, $\mu\in\mathcal R$ and $\mathcal R$ is $\mathcal B$-stable$)$, then
there is $\lambda\in\mathcal R$ that represents ${\rm B}$.
The same holds for a family $\mu_\alpha$ if every member of the family is represented by such a
structure.
\end{lemma}

\begin{proof}
The set
\begin{center}
$\mathcal R'=\big\{\nu\mid b*\nu\in\mathcal R\ \text{for all}\ b\in\mathcal B\big\}=\bigcap\limits_{b\in\mathcal B}b^{-1}*\mathcal R$
\end{center}
is closed, $\mathcal B$-stable, contains $\mu$ and is contained in $\mathcal R$.
The set $\GL(\mathbb V)*\mathcal R'$ is the image of the closed subset
$\{(g\mathcal B,\nu):\ g^{-1}*\nu\in\mathcal R'\}$ of $\GL(\mathbb V)/\mathcal B\times\mathcal X$ under the
projection to the second factor.
Since the flag variety $\GL(\mathbb V)/\mathcal B$ is complete, this projection is closed, so
$\GL(\mathbb V)*\mathcal R'$ is a closed set containing $\Or(\mu)$; hence it contains
$\overline{\Or(\mu)}\ni\lambda'$ for every structure $\lambda'$ representing ${\rm B}$, i.e.
$g*\lambda'\in\mathcal R'\subseteq\mathcal R$ for some $g\in\GL(\mathbb V)$.
For a family the same argument works with $\Or(\mu)$ replaced by $\bigcup_\alpha\Or(\mu_\alpha)$.
\end{proof}

In the description of the sets $\mathcal R$ we write $V_k=\langle f_1,\dots,f_k\rangle$ $(1\le k\le n)$,
where $f_1,\dots,f_n$ is a basis of $\mathbb V$ and $c_{ijk}^l,b_{ijk}^l$ are the structure constants in
this basis; thus $\{{\rm P},{\rm P},V_k\}\subseteq V_k$ means that $c_{ijk'}^l=0$ for all $i,j$, $k'\le k$
and $l>k$.
The other conditions are the vanishing of some structure constants and polynomial relations between
them.
Let $\mathcal B$ be the Borel subgroup of upper triangular matrices with respect to the basis
$f_1,\dots,f_n$, i.e. of the changes of basis $f_k\mapsto\sum_{j\le k}b_{jk}f_j$ with $b_{kk}\neq0$.
We omit the verification of the facts that $b*\mu\in\mathcal R$ for all $b\in\mathcal B$ (where $\mu$ is
the structure of ${\rm A}$ in the indicated basis) and that $\lambda\notin\mathcal R$ for any choice of a
basis of $\mathbb V$; these verifications are direct calculations.

For a structure ${\rm P}$ on $\mathbb V$ we denote by
\begin{center}
${\mathcal L}({\rm P})=\big\langle\{x,y,-\}\ \big|\ x,y\in\mathbb V\big\rangle\subseteq{\rm End}(\mathbb V)$
\end{center}
the span of the left multiplication operators.

\begin{lemma}\label{lem:stable}
Let $\Phi(x_1,\dots,x_m)$ be a linear combination of products of $x_1,\dots,x_m$ with respect to the
multiplications $\{-,-,-\}$ and $[-,-,-]$ $($a polynomial identity$)$.
Then the set $\mathcal R$ of the structures $\mu\in\mathcal X$ such that $\Phi$ vanishes identically on
$(\mathbb V,\mu)$ is closed and $\GL(\mathbb V)$-stable.
The sets $\{\mu\mid\dim{\mathcal L}(\mu)\le k\}$ and $\{\mu\mid\dim\mu^2\le k\}$ are also closed and
$\GL(\mathbb V)$-stable.
\end{lemma}

\begin{proof}
The first set is the intersection of the zero sets of the polynomials obtained by substituting basis
vectors in $\Phi$, and it is $\GL(\mathbb V)$-stable since an isomorphism of algebras maps products to
products.
The other two sets are given by the vanishing of all minors of order $k+1$ of matrices whose entries are
structure constants, and they are clearly $\GL(\mathbb V)$-stable.
\end{proof}

In particular, the sets of Lemma~\ref{lem:stable} can be used in Lemma~\ref{lem:borel}; for example,
${\rm A}\not\to{\rm B}$ if ${\mathcal L}({\rm A})<{\mathcal L}({\rm B})$ or ${\rm A}^2<{\rm B}^2$.

\medskip
\noindent{\bf The proofs of non-degenerations.}
By Lemma~\ref{lem:der}, we only have to consider the pairs ${\rm A},{\rm B}$ with
$\dim\Or({\rm A})>\dim\Or({\rm B})$ (for families, we compare the dimensions of the sets
$\{\Or(\mu_\alpha)\}$).
In the tables of non-degenerations they are grouped by the first algebra: the row of ${\rm A}$ lists
algebras ${\rm B}$ such that ${\rm A}\not\to{\rm B}$, and gives one closed set $\mathcal R$ which contains a
structure $\mu$ representing ${\rm A}$ with $b*\mu\in\mathcal R$ for all $b\in\mathcal B$ (for a family: such
a structure for every member of the family), but no structure representing any of these algebras
${\rm B}$; by Lemma~\ref{lem:borel}, ${\rm A}\not\to{\rm B}$.
If ${\rm B}$ is a family, it is enough to check this for one member of it (Lemma~\ref{lem:generic} below).
The set $\mathcal R$ is of one of the following two kinds.
\begin{itemize}
\item $\mathcal R$ is one of the $\GL(\mathbb V)$-stable sets of Lemma~\ref{lem:stable}.
Then ${\rm A}\in\mathcal R$ in any basis, and the indicated elements of ${\rm B}$ show that
${\rm B}\notin\mathcal R$.
\item $\mathcal R$ is defined in a basis $f_1,\dots,f_n$ of $\mathbb V$ as explained above.
The basis of ${\rm A}$ in which ${\rm A}\in\mathcal R$ is indicated in terms of the basis $e_1,\dots,e_n$
of the multiplication table of ${\rm A}$.
\end{itemize}
In the second case, to show that ${\rm B}$ admits no basis in which its structure lies in $\mathcal R$, we
use the Bruhat decomposition: every invertible matrix can be written as $UP_wb$, where $P_w$ is one of
the $n!$ permutation matrices, $U$ is upper unitriangular and $b\in\mathcal B$.
Since $\mathcal R$ is $\mathcal B$-stable, it is enough to show that for every $w$ the structure constants
of ${\rm B}$ in the basis given by $UP_w$, which are polynomials in the entries of $U$, do not satisfy
the equations of $\mathcal R$; this is done by Gr\"obner basis computations.

\subsection{The variety of complex $2$-dimensional post-$3$-Lie algebras}\label{sec:geo2}

\begin{proposition}\label{prop:geo2}
The variety $\mathcal V_2$ of complex $2$-dimensional post-$3$-Lie algebras is irreducible, it has
dimension $4$ and coincides with $\{\Or(\mathcal T_{02}^{\alpha})\}$.
In particular, $\mathcal V_2$ has no rigid algebras.
\end{proposition}

\begin{proof}
By Lemma~\ref{lem:dim2}, $\mathcal V_2$ consists of all pairs with zero bracket and arbitrary
structure constants $c_{12k}^l=-c_{21k}^l$ ($k,l=1,2$), that is, $\mathcal V_2$ is the space of all
$2\times2$ matrices $L$, an affine space of dimension $4$; in particular, it is irreducible.
The orbit of ${\rm P}_L$ is the set of matrices $s\,h^{-1}Lh$ ($s\in\C^*$, $h\in\GL_2(\C)$), so every
orbit has dimension at most $3$ and there are no rigid algebras.
The orbit dimensions are
$\dim \Or(\mathcal T_{01})=2$, $\dim \Or(\mathcal T_{02}^{1})=1$, $\dim \Or(\mathcal T_{02}^{\alpha})=3$ for
$\alpha\neq1$, and $\dim \Or(\mathcal T_{03})=3$; hence $\dim\{\Or(\mathcal T_{02}^{\alpha})\}=3+1=4$ and
$\{\Or(\mathcal T_{02}^{\alpha})\}=\mathcal V_2$.
Explicitly, the remaining algebras $\mathcal T_{01}$ and $\mathcal T_{03}$ are obtained by the following degenerations,
and every algebra degenerates to the zero algebra.
\end{proof}

{\small
\begin{longtable}{>{$}r<{$}@{${}\to{}$}>{$}l<{$}@{\hspace{0.75em}}|@{\hspace{0.75em}}l@{\hspace{2em}}l}
\hline
\endfirsthead
\hline
\endhead
\hline
\endfoot
\mathcal T_{02}^{2} & \mathcal T_{01} & ${\rm E}^t_{1}=t e_1$ & ${\rm E}^t_{2}=-e_1+e_2$\\
\hline
\mathcal T_{02}^{1+t^2} & \mathcal T_{03} & ${\rm E}^t_{1}=t e_1$ & ${\rm E}^t_{2}=-t^{-1}e_1+t^{-1}e_2$\\
\end{longtable}
}

\subsection{The variety of complex $3$-dimensional post-$3$-Lie algebras}\label{sec:geo3}

\noindent{\bf Orbit dimensions.}
Let $\mathcal V_3$ be the variety of all $3$-dimensional post-$3$-Lie algebra structures.
For an algebra ${\rm A}$ we have $\dim\Or({\rm A})=9-\dim\Der({\rm A})$, and for a family $\mu_\alpha$ with $r$
parameters (each algebra of the family is isomorphic to only finitely many members of the family)
$\dim\{\Or(\mu_\alpha)\}=9-\dim\Der(\mu_\alpha)+r$, where $\Der(\mu_\alpha)$ is the derivation algebra of a
generic member of the family.
The algebras and families that give the irreducible components are listed in the following table.
\begin{center}
\begin{tabular}{l|c|c}
\hline
& $\dim\Der$ & $\dim\{\Or(\cdot)\}$\\
\hline
$\mathcal A_{01}^{\alpha,\beta,\gamma}$ & $0$ & $12$\\
\hline
$\mathcal B_{06}^{\alpha,\beta}$ & $1$ & $10$\\
\hline
$\mathcal B_{11}^{\alpha}$, $\mathcal B_{13}^{\alpha}$, $\mathcal B_{16}^{\alpha}$, $\mathcal B_{19}^{\alpha}$,
$\mathcal B_{25}^{\alpha}$ & $0$ & $10$\\
\hline
$\mathcal B_{01}^{\alpha,\beta}$, $\mathcal B_{21}^{\alpha,\beta}$ & $2$ & $9$\\
\hline
$\mathcal B_{29}^{\alpha}$, $\mathcal B_{32}^{\alpha}$ & $1$ & $9$\\
\hline
$\mathfrak L$ & $6$ & $3$\\
\hline
\end{tabular}
\end{center}

\medskip
\noindent{\bf A lemma on families.}
The following statement is used for those non-degenerations in $\mathcal V_3$ whose second argument is a
family.

\begin{lemma}\label{lem:generic}
Let $\mathcal R\subseteq\mathcal X$ be a closed subset, let $\mu_\alpha$ be a family such that every member
$\mu_\alpha$ is represented by a structure $\mu'_\alpha$ with $b*\mu'_\alpha\in\mathcal R$ for all
$b\in\mathcal B$, and let $\lambda_\beta$ be a family of algebras whose structure constants depend
polynomially on $\beta$.
If some member $\lambda_{\beta_0}$ is not represented by a structure lying in $\mathcal R$,
then $\lambda_\beta\notin\{\Or(\mu_\alpha)\}$ for all $\beta$ outside a proper closed subset of the
parameter space; in particular, $\{\Or(\lambda_\beta)\}\not\subseteq\{\Or(\mu_\alpha)\}$.
\end{lemma}

\begin{proof}
Let $\mathcal R'=\{\nu\mid b*\nu\in\mathcal R\ \text{for all}\ b\in\mathcal B\}$.
By the proof of Lemma~\ref{lem:borel}, $\GL(\mathbb V)*\mathcal R'$ is closed and contains
$\{\Or(\mu_\alpha)\}$.
The map $\beta\mapsto\lambda_\beta$ is polynomial, so the preimage of $\GL(\mathbb V)*\mathcal R'$ is closed;
it does not contain $\beta_0$, since $\mathcal R'\subseteq\mathcal R$.
Hence $\lambda_\beta\notin\{\Or(\mu_\alpha)\}$ for $\beta$ in a non-empty open (hence dense) subset, and,
since $\{\Or(\mu_\alpha)\}$ is closed and $\GL(\mathbb V)$-stable,
$\{\Or(\lambda_\beta)\}\not\subseteq\{\Or(\mu_\alpha)\}$.
\end{proof}

{ 
\medskip
\noindent{\bf Algebras of type I.}
The following lemma shows, without explicit degenerations, that all algebras of type I lie in one
irreducible component.

\begin{lemma}\label{lem:typeI}
The set $\mathcal V_3^{\rm I}$ of all structures of type I (zero bracket and $\db xyz=0$ for all $x,y,z$) is
closed, and $\mathcal V_3^{\rm I}=\{\Or(\mathcal A_{01}^{\alpha,\beta,\gamma})\}$.
In particular, every algebra of type I belongs to $\{\Or(\mathcal A_{01}^{\alpha,\beta,\gamma})\}$.
\end{lemma}

\begin{proof}
The set $\mathcal V_3^{\rm I}$ is defined by polynomial equations, hence it is closed; it contains
$\mathcal A_{01}^{\alpha,\beta,\gamma}$ and is $\GL(\mathbb V)$-stable, so
$\{\Or(\mathcal A_{01}^{\alpha,\beta,\gamma})\}\subseteq\mathcal V_3^{\rm I}$.
We prove the converse inclusion in three steps.

{\it Step 1: the structures $\mathcal D^{\alpha}$.}
For $\alpha\in\C^6$ let $\mathcal D^{\alpha}$ be the structure $\{e_i,e_j,e_i\}=\alpha_{ij}e_i$ ($i\neq j$) of
Case~I.A.
If $\alpha_{12}\alpha_{23}\alpha_{31}\neq0$, choose $t_1,t_2,t_3\in\C^*$ with
$t_1t_2\alpha_{12}=t_2t_3\alpha_{23}=t_3t_1\alpha_{31}=1$; in the basis $t_1e_1,t_2e_2,t_3e_3$ the structure
$\mathcal D^{\alpha}$ is $\mathcal A_{01}^{\alpha',\beta',\gamma'}$ for suitable $\alpha',\beta',\gamma'$.
Thus the closed set $\{\Or(\mathcal A_{01}^{\alpha,\beta,\gamma})\}$ contains a non-empty open subset of the linear
space $\{\mathcal D^{\alpha}\mid\alpha\in\C^6\}$, hence it contains all structures $\mathcal D^{\alpha}$.

{\it Step 2: commuting triples.}
Every triple $(L_1,L_2,L_3)$ of pairwise commuting $3\times3$ matrices is a limit of triples of pairwise
commuting diagonalizable matrices.
Indeed, let $A$ be the unital subalgebra of $M_3(\C)$ generated by $L_1,L_2,L_3$.
If $A\subseteq\C[Z]$ for some matrix $Z$, then $L_k=f_k(Z)$ for some polynomials $f_k$; choose matrices
$Z_\varepsilon\to Z$ with three different eigenvalues (for example, $Z_\varepsilon=Z+\varepsilon\diag(1,2,3)$ in a
basis in which $Z$ is upper triangular), then $f_k(Z_\varepsilon)\to L_k$ are commuting diagonalizable matrices.
This is the case if some $X\in A$ has a minimal polynomial of degree $3$ (then the centralizer of $X$ is $\C[X]$),
if $\dim A\le2$ (then $A=\langle1,X\rangle$), and if $A$ contains a non-trivial idempotent $e$ (then
$A\subseteq\C e\oplus\C[Y]$ with respect to the decomposition $\C^3=e\C^3\oplus(1-e)\C^3$, where $e\C^3$ is a
line, say, and $A\subseteq\C[Z]$ for $Z=\lambda e+Y$ with $\lambda$ different from the eigenvalues of $Y$).
Otherwise $A=\C1\oplus N$, where $\dim N=2$ and $X^2=0$ for every $X\in N$; then $N^2=0$ and every
non-zero $X\in N$ has rank one, so all elements of $N$ have a common image or a common kernel, and in a
suitable basis $N=\langle E_{13},E_{23}\rangle$ or $N=\langle E_{12},E_{13}\rangle$.
The second case reduces to the first one by the transposition of matrices and the permutation
$e_1\leftrightarrow e_3$.
In the first case $L_k=c_k+a_kE_{13}+b_kE_{23}$, and we put
\[
L_k^{\varepsilon}=c_k+a_kX_\varepsilon+b_kY_\varepsilon,\qquad
X_\varepsilon=E_{13}+\varepsilon E_{33},\qquad Y_\varepsilon=E_{23}+\varepsilon(E_{11}-E_{21}+E_{33}).
\]
The matrices $X_\varepsilon$ and $Y_\varepsilon$ commute, and for $\varepsilon\neq0$ they have the common eigenbasis
$e_2$, $e_1-e_2$, $e_1+\varepsilon e_3$; hence $L_k^{\varepsilon}\to L_k$ are commuting diagonalizable matrices.

{\it Step 3.}
Let $\mu\in\mathcal V_3^{\rm I}$ be given by $L_1,L_2,L_3$; by Lemma~\ref{lem:criterion} they commute and
$u=\sum_kL_ke_k=0$.
By Step~2 there are commuting diagonalizable matrices $L_k^{\varepsilon}\to L_k$.
Put $u^\varepsilon=\sum_kL_k^{\varepsilon}e_k$ and $M_k^{\varepsilon}=L_k^{\varepsilon}-u^\varepsilon_k\cdot1$.
The matrices $M_k^\varepsilon$ commute, are simultaneously diagonalizable, satisfy
$\sum_kM_k^\varepsilon e_k=u^\varepsilon-u^\varepsilon=0$ and tend to $L_k-u_k\cdot1=L_k$.
By Lemma~\ref{lem:criterion}, they define structures $\mu_\varepsilon\in\mathcal V_3^{\rm I}$ with
$\mu_\varepsilon\to\mu$.
In a basis of common eigenvectors of $M_1^\varepsilon,M_2^\varepsilon,M_3^\varepsilon$ the operators of
$\mu_\varepsilon$ are diagonal (Lemma~\ref{lem:basechange}), i.e. $\mu_\varepsilon$ is isomorphic to some
$\mathcal D^{\alpha}$ (Case~I.A).
By Step~1, $\mu_\varepsilon\in\{\Or(\mathcal A_{01}^{\alpha,\beta,\gamma})\}$, and hence
$\mu\in\{\Or(\mathcal A_{01}^{\alpha,\beta,\gamma})\}$.
\end{proof}
}

\begin{theoremC}
The variety $\mathcal V_3$ of complex $3$-dimensional post-$3$-Lie algebras has dimension $12$ and $12$
irreducible components: the closures of the families
$\mathcal A_{01}^{\alpha,\beta,\gamma}$ (of dimension $12$);
$\mathcal B_{06}^{\alpha,\beta}$, $\mathcal B_{11}^{\alpha}$, $\mathcal B_{13}^{\alpha}$, $\mathcal B_{16}^{\alpha}$,
$\mathcal B_{19}^{\alpha}$, $\mathcal B_{25}^{\alpha}$ (of dimension $10$);
$\mathcal B_{01}^{\alpha,\beta}$, $\mathcal B_{21}^{\alpha,\beta}$, $\mathcal B_{29}^{\alpha}$, $\mathcal B_{32}^{\alpha}$
(of dimension $9$), and the orbit closure of $\mathfrak L$ (of dimension $3$).
In particular, $\mathfrak L$ is the only rigid algebra in $\mathcal V_3$.
\end{theoremC}

\noindent{\it Proof.}
By Lemma~\ref{lem:bracket} and Theorem~A, every algebra of $\mathcal V_3$ is isomorphic to $\mathfrak L$,
to the zero algebra, or to one of the algebras $\mathcal A_{01}^{\alpha,\beta,\gamma}$--$\mathcal A_{43}$,
$\mathcal B_{01}$--$\mathcal B_{45}$.
The twelve sets of the theorem are irreducible and closed.
Hence it is enough to prove that every algebra belongs to one of them (degenerations) and that none of
them is contained in another one (non-degenerations).

\medskip
\noindent{\bf Degenerations.}
By Lemma~\ref{lem:typeI}, all algebras of type I belong to $\{\Or(\mathcal A_{01}^{\alpha,\beta,\gamma})\}$.

{}

For the algebras of type II the list of degenerations has $39$ elements; they are given in the following table
(two rows are needed for each of $\mathcal B_{17}^{\alpha}$, $\mathcal B_{27}^{\beta}$, $\mathcal B_{39}^{\alpha}$ and
$\mathcal B_{40}^{\alpha}$, according to the value of the parameter; the conditions on the parameters of the target
are written under the degeneration, and in the rows with a square root a fixed value of the square root is chosen).
By these degenerations, every algebra of type II belongs to one of the sets
\[
\begin{array}{c}
\{\Or(\mathcal B_{01}^{\alpha,\beta})\},\ 
\{\Or(\mathcal B_{06}^{\alpha,\beta})\},\ 
\{\Or(\mathcal B_{11}^{\alpha})\},\ 
\{\Or(\mathcal B_{13}^{\alpha})\},\
\{\Or(\mathcal B_{16}^{\alpha})\},\\ 
\{\Or(\mathcal B_{19}^{\alpha})\},\ 
\{\Or(\mathcal B_{21}^{\alpha,\beta})\},\ 
\{\Or(\mathcal B_{25}^{\alpha})\},\
\{\Or(\mathcal B_{29}^{\alpha})\},\
\{\Or(\mathcal B_{32}^{\alpha})\};
\end{array}
\]
Here we use the transitivity of degenerations for the three degenerations of this table
whose source is not one of these families: $\mathcal B_{02}^{\alpha}$ belongs to
$\{\Or(\mathcal B_{01}^{\alpha,\beta})\}$, $\mathcal B_{08}^{\alpha}$ belongs to $\{\Or(\mathcal B_{06}^{\alpha,\beta})\}$ and
$\mathcal B_{09}^{\alpha}$ belongs to $\{\Or(\mathcal B_{11}^{\alpha})\}$, hence so do $\mathcal B_{04}$,
$\mathcal B_{36}$ and $\mathcal B_{38}$, respectively.
Every algebra degenerates to the zero algebra.
Consequently, $\mathcal V_3$ is the union of the twelve irreducible closed sets listed in the theorem.

{\small
\setlength{\LTleft}{0pt}\setlength{\LTright}{0pt}
\begin{longtable}{lcl|lll}

\hline 
$\mathcal B_{01}^{1+t,\alpha}$ & $\to$&$ \mathcal B_{02}^{\alpha}$ & 
${\rm E}^t_{1}=t^3e_1$ & ${\rm E}^t_{2}=-t^2e_1-t^3e_2$ & ${\rm E}^t_{3}=-t^{-3}e_3$\\
\hline
$\mathcal B_{01}^{\alpha,\alpha+t} $ & $\to$&$ \mathcal B_{03}^{\alpha}$ & ${\rm E}^t_{1}=t^{-3}e_1$ & ${\rm E}^t_{2}=e_2$ & ${\rm E}^t_{3}=-t^{-1}e_2+e_3$\\
\hline

$\mathcal B_{02}^{1+t} $ & $\to$&$ \mathcal B_{04}$ & 
${\rm E}^t_{1}=e_1$ & ${\rm E}^t_{2}=-t^{-1}e_1+e_2$ & ${\rm E}^t_{3}=-t^{-1}e_2+e_3$\\
\hline
$\mathcal B_{06}^{\alpha,\beta} $ & $\to$&$ \mathcal B_{05}^{\alpha,\beta}$ & ${\rm E}^t_{1}=t^3e_1$ & ${\rm E}^t_{2}=t^{-3}e_2$ & ${\rm E}^t_{3}=t^{-3}e_3$\\
\hline
$\mathcal B_{06}^{-1+t,\alpha} $ & $\to$&$ \mathcal B_{07}^{\alpha}$ & ${\rm E}^t_{1}=t^3e_1+t^2e_2$ & ${\rm E}^t_{2}=t^3e_2$ & ${\rm E}^t_{3}=t^{-3}e_3$\\
\hline
$\mathcal B_{06}^{-1+t,\alpha} $ & $\to$&$ \mathcal B_{08}^{\alpha}$ 
& ${\rm E}^t_{1}=e_1+t^{-1}e_2$ & ${\rm E}^t_{2}=e_2$ & ${\rm E}^t_{3}=e_3$\\
\hline
$\mathcal B_{11}^{\alpha} $ & $\to$&$ \mathcal B_{09}^{\alpha}$ & ${\rm E}^t_{1}=t^3e_1$ & ${\rm E}^t_{2}=t^3e_2$ & ${\rm E}^t_{3}=t^{-3}e_3$\\
\hline
$\mathcal B_{11}^{\alpha} $ & $\to$&$ \mathcal B_{10}^{\alpha}$ & ${\rm E}^t_{1}=e_1$ & ${\rm E}^t_{2}=t^{-1}e_2$ & ${\rm E}^t_{3}=t e_3$\\
\hline
$\mathcal B_{13}^{\alpha} $ & $\to$&$ \mathcal B_{12}^{\alpha}$ & ${\rm E}^t_{1}=t^3e_1$ & ${\rm E}^t_{2}=t^{-3}e_2$ & ${\rm E}^t_{3}=t^{-3}e_3$\\
\hline
$\mathcal B_{13}^{\alpha} $ & $\to$&$ \mathcal B_{14}^{\alpha}$ & ${\rm E}^t_{1}=t^{-1}e_1$ & ${\rm E}^t_{2}=t e_2$ & ${\rm E}^t_{3}=t^3e_3$\\
\hline
$\mathcal B_{16}^{\alpha} $ & $\to$&$ \mathcal B_{15}^{\alpha}$ & ${\rm E}^t_{1}=t^3e_1$ & ${\rm E}^t_{2}=e_2$ & ${\rm E}^t_{3}=t^{-3}e_3$\\
\hline
$\mathcal B_{16}^{\alpha} $ & $\to$&$ \mathcal B_{17}^{\alpha}$ & 
\multicolumn{3}{l}{${\rm E}^t_{1}=\frac 1t\big(e_1-\sqrt{\tfrac{2}{\alpha+2}}\,e_2+\tfrac{1}{\alpha+2}e_3\big)$\quad ${\rm E}^t_{2}=t\big(\sqrt{\tfrac{\alpha+2}{2}}\,e_2-e_3\big)$ \quad ${\rm E}^t_{3}=\tfrac{\alpha+2}{2}t^3e_3$}\\
\hline
$\mathcal B_{16}^{-2}$ & $\to$&$ \mathcal B_{18}$& ${\rm E}^t_{1}=e_1+t^{-1}e_2+\tfrac12t^{-2}e_3$ & ${\rm E}^t_{2}=-t e_2-e_3$ & ${\rm E}^t_{3}=t^2e_3$\\
\hline
$\mathcal B_{19}^{t^{-6}} $ & $\to$&$ \mathcal B_{20}$ & ${\rm E}^t_{1}=t^3e_1$ & ${\rm E}^t_{2}=t e_2$ & ${\rm E}^t_{3}=t^{-1}e_3$\\
\hline
$\mathcal B_{21}^{1+t,\alpha} $ & $\to$&$ \mathcal B_{22}^{\alpha}$ & ${\rm E}^t_{1}=t^{-3}e_1+t^{-4}e_3$ & ${\rm E}^t_{2}=t^3e_2$ & ${\rm E}^t_{3}=-t^{-3}e_3$\\
\hline
$\mathcal B_{21}^{\alpha,\alpha+t} $ & $\to$&$ \mathcal B_{23}^{\alpha}$ & ${\rm E}^t_{1}=e_1+t^{-1}e_2$ & ${\rm E}^t_{2}=e_2$ & ${\rm E}^t_{3}=t^{-3}e_3$\\
\hline
$\mathcal B_{21}^{1+t,1-t} $ & $\to$&$ \mathcal B_{24}$ & ${\rm E}^t_{1}=e_1-\tfrac12t^{-1}e_2+t^{-2}e_3$ & ${\rm E}^t_{2}=e_2-t^{-1}e_3$ & ${\rm E}^t_{3}=-e_3$\\
\hline
$\mathcal B_{25}^{t^{-6}} $ & $\to$&$ \mathcal B_{26}$ & ${\rm E}^t_{1}=e_1$ & ${\rm E}^t_{2}=t^2e_2$ & ${\rm E}^t_{3}=t^{-2}e_3$\\
\hline
$\mathcal B_{25}^{\beta(1+\beta)^{-3/2}} $ & $\to$&$ \mathcal B_{27}^{\beta}$ & \multicolumn{3}{l}{${\rm E}^t_{1}=te_1$\hspace{2.5em}${\rm E}^t_{2}=t^{-1}\big(-e_1+\sqrt{1+\beta}\,e_2+\tfrac{1}{\sqrt{1+\beta}}e_3\big)$ \quad ${\rm E}^t_{3}=\tfrac{t}{\sqrt{1+\beta}}e_3$}\\
\hline
$\mathcal B_{25}^{\frac{\sqrt3(2+t^2)}{9}} $ & $\to$&$ \mathcal B_{28}$& \multicolumn{3}{l}{${\rm E}^t_{1}=te_1$ \quad 
${\rm E}^t_{2}=t^{-1}(-e_1+\sqrt3\,e_2+\tfrac{\sqrt3}{3}e_3)$ \quad 
${\rm E}^t_{3}=\tfrac{\sqrt3}{3}te_3$}\\
\hline
$\mathcal B_{29}^{1+t} $ & $\to$&$ \mathcal B_{30}$ & \multicolumn{3}{l}{${\rm E}^t_{1}=e_1+(\tfrac12t^{-2}+\tfrac14t^{-1}-\tfrac18)e_2+t^{-1}e_3$\hspace{2.5em}${\rm E}^t_{2}=e_2$\quad ${\rm E}^t_{3}=t^{-1}e_2+e_3$}\\
\hline
$\mathcal B_{32}^{-1-t} $ & $\to$&$ \mathcal B_{31}$ & ${\rm E}^t_{1}=-i e_1$ & ${\rm E}^t_{2}=e_2-t^{-1}e_3$ & ${\rm E}^t_{3}=e_3$\\
\hline
$\mathcal B_{29}^{-1+t} $ & $\to$&$ \mathcal B_{33}$ & ${\rm E}^t_{1}=e_1+t^{-1}e_2$ & ${\rm E}^t_{2}=e_2$ & ${\rm E}^t_{3}=e_3$\\
\hline
$\mathcal B_{06}^{\alpha,\alpha-\alpha t^2} $ & $\to$&$ \mathcal B_{34}^{\alpha}$ & ${\rm E}^t_{1}=te_3$ & ${\rm E}^t_{2}=t^{-1}e_1-(\alpha t)^{-1}e_3$ & ${\rm E}^t_{3}=e_2$\\
\hline
$\mathcal B_{06}^{(\alpha-1)t,\alpha t} $ & $\to$&$ \mathcal B_{35}^{\alpha}$ & ${\rm E}^t_{1}=e_3$ & ${\rm E}^t_{2}=e_1+t^{-1}e_3$ & ${\rm E}^t_{3}=e_2$\\
\hline
$\mathcal B_{08}^{-1+t^2} $ & $\to$&$ \mathcal B_{36}$ & ${\rm E}^t_{1}=t e_1$ & ${\rm E}^t_{2}=-t^{-1}e_1-t^{-1}e_3$ & ${\rm E}^t_{3}=-t^{-1}e_2$\\
\hline
$\mathcal B_{13}^{1+2t^2} $ & $\to$&$ \mathcal B_{37}$ & \multicolumn{3}{l}{${\rm E}^t_{1}=-te_3$\hspace{2.5em}${\rm E}^t_{2}=\tfrac12t^{-1}(2e_1-e_2+e_3)+\tfrac12t(e_2-3e_3)$ \quad ${\rm E}^t_{3}=te_2$}\\
\hline
$\mathcal B_{09}^{1-t^2} $ & $\to$&$ \mathcal B_{38}$ & ${\rm E}^t_{1}=t e_1$ & ${\rm E}^t_{2}=t^{-1}e_1+e_3$ & ${\rm E}^t_{3}=-e_2$\\
\hline
$\mathcal B_{06}^{\alpha,1+\alpha+t} $ & $\to$&$ \mathcal B_{39}^{\alpha}$ & ${\rm E}^t_{1}=t^3e_1$ & ${\rm E}^t_{2}=-t^{-3}e_2$ & ${\rm E}^t_{3}=t^{-4}e_2+t^{-3}e_3$\\
\hline
$\mathcal B_{06}^{\alpha,1+\alpha+t}$ & $\to$&$ \mathcal B_{40}^{\alpha}$ & ${\rm E}^t_{1}=e_1-\frac{1}{(\alpha+1)t}e_2$ & ${\rm E}^t_{2}=e_2$ & ${\rm E}^t_{3}=-t^{-1}e_2+e_3$\\
\hline
$\mathcal B_{06}^{-1-t^2,0} $ & $\to$&$ \mathcal B_{41}$ & ${\rm E}^t_{1}=t e_1$ & ${\rm E}^t_{2}=-e_2$ & ${\rm E}^t_{3}=t^{-2}e_2+t^{-1}e_3$\\
\hline
$\mathcal B_{13}^{t} $ & $\to$&$ \mathcal B_{42}$ & ${\rm E}^t_{1}=t^2e_1$ & ${\rm E}^t_{2}=t^{-2}e_2$ & ${\rm E}^t_{3}=t^{-3}e_2+t^{-3}e_3$\\
\hline
$\mathcal B_{13}^{t^2} $ & $\to$&$ \mathcal B_{43}$ & ${\rm E}^t_{1}=t e_1$ & ${\rm E}^t_{2}=t^{-1}e_2$ & ${\rm E}^t_{3}=t^{-3}e_2+t^{-3}e_3$\\
\hline
$\mathcal B_{11}^{2-t^2} $ & $\to$&$ \mathcal B_{44}$ & ${\rm E}^t_{1}=e_1$ & ${\rm E}^t_{2}=t e_2$ & ${\rm E}^t_{3}=t^{-1}e_2+t^{-1}e_3$\\
\hline
$\mathcal B_{11}^{2+t} $ & $\to$&$ \mathcal B_{45}$ 
& ${\rm E}^t_{1}=t e_1$ & ${\rm E}^t_{2}=t e_2$ & ${\rm E}^t_{3}=-e_2+t^{-1}e_3$\\
\end{longtable}
}

\medskip
\noindent{\bf Non-degenerations.}
The non-degenerations are given in the following table; they are proved as explained in
Section~\ref{sec:geodef}.
In the first two rows the set $\mathcal R$ is $\GL(\mathbb V)$-stable (Lemma~\ref{lem:stable}).
In the last two rows $\mathcal R$ is defined in a basis $f_1,f_2,f_3$ of $\mathbb V$: the equations
$c_{ij1}^2=c_{ij1}^3=c_{ij2}^3=0$ mean that $\{{\rm P},{\rm P},V_1\}\subseteq V_1$ and
$\{{\rm P},{\rm P},V_2\}\subseteq V_2$, the remaining equations are linear relations between the
structure constants, and a direct computation shows that these sets are $\mathcal B$-stable.
For the families of the right parts of the last two rows it was checked that
$\mathcal B_{01}^{2/7,-5/3}$, $\mathcal B_{21}^{2/7,3/5}$, $\mathcal B_{29}^{2/7}$ and $\mathcal B_{32}^{3/7}$ are not
represented by structures in $\mathcal R$; by Lemma~\ref{lem:generic} this is enough.

{\footnotesize
\begin{longtable}{c@{\hspace{0.8em}}|@{\hspace{0.8em}}l}
\hline
\endfirsthead
\hline
\endhead
\hline
\endfoot
$\mathcal A_{01}^{\alpha,\beta,\gamma}\not\to\left\{\begin{array}{c}
\mathcal B_{01}^{\alpha,\beta},\ \mathcal B_{06}^{\alpha,\beta},\\
\mathcal B_{11}^{\alpha},\ \mathcal B_{13}^{\alpha},\ \mathcal B_{16}^{\alpha},\\
\mathcal B_{19}^{\alpha},\ \mathcal B_{21}^{\alpha,\beta},\ \mathcal B_{25}^{\alpha},\\
\mathcal B_{29}^{\alpha},\ \mathcal B_{32}^{\alpha},\ \mathfrak L
\end{array}\right\}$ &
\begin{tabular}{@{}l@{}}
$\mathcal R=\left\{{\rm P}\ \middle|\ c_{ijk}^l+c_{jki}^l+c_{kij}^l+b_{ijk}^l=0\right\}$\\
\quad (for all $i,j,k,l$), i.e. $\db xyz=0$ for all $x,y,z$;\\[2pt]
$\mathcal A_{01}^{\alpha,\beta,\gamma}\in\mathcal R$ (it is of type I),\\[2pt]
but ${\rm B}\cap\mathcal R=\varnothing$ for all ${\rm B}$ in the right part:\\
$\db{e_1}{e_2}{e_3}\neq0$
\end{tabular}\\
\hline
$\left\{\begin{array}{c}
\mathcal B_{01}^{\alpha,\beta},\ \mathcal B_{06}^{\alpha,\beta},\\
\mathcal B_{11}^{\alpha},\ \mathcal B_{13}^{\alpha},\ \mathcal B_{16}^{\alpha},\\
\mathcal B_{19}^{\alpha},\ \mathcal B_{21}^{\alpha,\beta},\ \mathcal B_{25}^{\alpha},\\
\mathcal B_{29}^{\alpha},\ \mathcal B_{32}^{\alpha}
\end{array}\right\}\not\to\mathfrak L$ &
\begin{tabular}{@{}l@{}}
$\mathcal R=\left\{{\rm P}\ \middle|\ b_{ijk}^l=0\ \text{for all}\ i,j,k,l\right\}$;\\[2pt]
all algebras of the left part belong to $\mathcal R$,\\[2pt]
but $\mathfrak L\cap\mathcal R=\varnothing$: $[e_1,e_2,e_3]\neq0$
\end{tabular}\\
\hline
\begin{tabular}{@{}c@{}}
$\left\{\begin{array}{c}
\mathcal B_{06}^{\alpha,\beta},\ \mathcal B_{11}^{\alpha},\ \mathcal B_{13}^{\alpha},\\
\mathcal B_{16}^{\alpha},\ \mathcal B_{19}^{\alpha}
\end{array}\right\}\not\to$\\[10pt]
$\left\{\begin{array}{c}
\mathcal B_{01}^{\alpha,\beta},\ \mathcal B_{21}^{\alpha,\beta},\\
\mathcal B_{29}^{\alpha},\ \mathcal B_{32}^{\alpha}
\end{array}\right\}$
\end{tabular} &
\begin{tabular}{@{}l@{}}
$\mathcal R=\left\{{\rm P}\ \middle|\ \begin{array}{l}
b_{123}^1=b_{123}^2=b_{123}^3=0,\\
c_{ij1}^2=c_{ij1}^3=c_{ij2}^3=0\ \ (1\le i,j\le3),\\
\dim{\mathcal L}({\rm P})\le2,\\
c_{232}^2-c_{233}^3=c_{231}^1+c_{312}^1+c_{123}^1,\\
c_{123}^2+c_{313}^3=0,\ \ c_{122}^2=2c_{123}^3
\end{array}\right\}$;\\[2pt]
$\mathcal B_{06}^{\alpha,\beta},\mathcal B_{11}^{\alpha},\mathcal B_{13}^{\alpha},\mathcal B_{16}^{\alpha},\mathcal B_{19}^{\alpha}\in\mathcal R$\\
(take $f_1=e_3$, $f_2=e_2$, $f_3=e_1$),\\[2pt]
but ${\rm B}\cap\mathcal R=\varnothing$ for all ${\rm B}$ in the right part
\end{tabular}\\
\hline
$\mathcal B_{25}^{\alpha}\not\to\left\{\begin{array}{c}
\mathcal B_{01}^{\alpha,\beta},\\
\mathcal B_{21}^{\alpha,\beta},\\
\mathcal B_{29}^{\alpha},\\
\mathcal B_{32}^{\alpha}
\end{array}\right\}$ &
\begin{tabular}{@{}l@{}}
$\mathcal R=\left\{{\rm P}\ \middle|\ \begin{array}{l}
b_{123}^1=b_{123}^2=b_{123}^3=0,\\
c_{ij1}^2=c_{ij1}^3=c_{ij2}^3=0\ \ (1\le i,j\le3),\\
c_{123}^2=0,\ \ c_{231}^1+2c_{312}^1+2c_{123}^1=0,\\
c_{232}^2=c_{233}^3=c_{231}^1+c_{312}^1+c_{123}^1,\\
c_{311}^1=2c_{312}^2,\ \ c_{313}^3=c_{312}^2,\\
c_{121}^1=2c_{123}^3,\ \ c_{122}^2=c_{123}^3
\end{array}\right\}$;\\[2pt]
$\mathcal B_{25}^{\alpha}\in\mathcal R$ (take $f_1=e_3$, $f_2=e_2$, $f_3=e_1$),\\[2pt]
but ${\rm B}\cap\mathcal R=\varnothing$ for all ${\rm B}$ in the right part
\end{tabular}\\
\end{longtable}
}

It remains to show that none of the twelve sets of the theorem is contained in another one.
\begin{enumerate}[\rm (A)]
\item The set $\{\Or(\mathcal A_{01}^{\alpha,\beta,\gamma})\}$ has the maximal dimension $12$, so it is not contained in
another set; by the first row of the table of non-degenerations no other set is contained in
$\{\Or(\mathcal A_{01}^{\alpha,\beta,\gamma})\}$.
\item By the second row of the table of non-degenerations, $\overline{\Or(\mathfrak L)}$ is not contained in the
other sets; since $\dim\Or(\mathfrak L)=3$ is smaller than the dimensions of all other sets, no other set
is contained in $\overline{\Or(\mathfrak L)}$.
\item Two different sets of the same dimension are not contained in one another, since otherwise they
coincide and their generic algebras are isomorphic, which contradicts Theorem~A.
In particular, no $10$-dimensional set is contained in another set (by dimension and by (A), (B)).
\item By the third and the fourth rows of the table of non-degenerations and Lemma~\ref{lem:generic}, none of the
$9$-dimensional sets $\{\Or(\mathcal B_{01}^{\alpha,\beta})\}$, $\{\Or(\mathcal B_{21}^{\alpha,\beta})\}$,
$\{\Or(\mathcal B_{29}^{\alpha})\}$, $\{\Or(\mathcal B_{32}^{\alpha})\}$ is contained in a $10$-dimensional set.
\end{enumerate}
Hence all twelve sets are irreducible components, and $\dim\mathcal V_3=12$.
Finally, $\mathfrak L$ is the only rigid algebra, since every other component is the closure of a
family of orbits of smaller dimension.
\hfill$\square$

\subsection{The variety of complex $4$-dimensional nilpotent post-$3$-Lie algebras}\label{sec:geo4}

\begin{theoremD}
The variety $\N_4$ of complex $4$-dimensional nilpotent post-$3$-Lie algebras has dimension $14$
and it has two irreducible components:
\begin{center}
$\mathcal C_1=\{\Or(\PP_{11}^{\alpha,\beta})\}$ \ $(\dim\mathcal C_1=14)$ \qquad and \qquad
$\mathcal C_2=\{\Or(\PP_{03}^{\alpha,\beta,\gamma})\}$ \ $(\dim\mathcal C_2=13)$.
\end{center}
In particular, $\N_4$ has no rigid algebras.
\end{theoremD}

\noindent{\it Proof.}
By Theorem~B, every algebra of $\N_4$ is isomorphic to the zero algebra or to one of the algebras
$\PP_{01}$--$\PP_{24}$.
It is enough to prove that every algebra belongs to $\mathcal C_1$ or to $\mathcal C_2$ (degenerations)
and that neither of $\mathcal C_1,\mathcal C_2$ contains the other one (non-degenerations).

\medskip
\noindent{\bf Degenerations.}
The list of degenerations has $22$ elements; for each of them a parametrized basis is given in the
following table.
By these degenerations, every algebra of Theorem~B belongs to $\mathcal C_1$ or to $\mathcal C_2$, and every
algebra degenerates to the zero algebra; hence $\N_4=\mathcal C_1\cup\mathcal C_2$.

{\small
\begin{longtable}{rcl|llll}
\hline
$\PP_{11}^{0,0} $&$\to$&$ \PP_{01}$ & ${\rm E}^t_{1}=e_1$ & ${\rm E}^t_{2}=e_2$ & ${\rm E}^t_{3}=e_3$ & ${\rm E}^t_{4}=t^{-1}e_4$\\
\hline
$\PP_{11}^{0,0} $&$\to$&$ \PP_{02}$ & \multicolumn{2}{l}{${\rm E}^t_{1}=e_1-t^{-1}e_3+t^{-2}e_4$} & \multicolumn{2}{l}{${\rm E}^t_{2}=e_2$}\\
&& & \multicolumn{2}{l}{${\rm E}^t_{3}=e_3-t^{-1}e_4$} & \multicolumn{2}{l}{${\rm E}^t_{4}=t^{-1}e_4$}\\
\hline
$\PP_{03}^{\alpha,\alpha+t,\beta} $&$\to$&$ \PP_{04}^{\alpha,\beta}$ & ${\rm E}^t_{1}=e_1$ & ${\rm E}^t_{2}=-t^{-1}e_1+e_2$ & ${\rm E}^t_{3}=e_3$ & ${\rm E}^t_{4}=e_4$\\
\hline
$\PP_{03}^{\alpha,\alpha+t,\alpha+2t} $&$\to$&$ \PP_{05}^{\alpha}$ & 
\multicolumn{2}{l}{${\rm E}^t_{1}=e_1$} & \multicolumn{2}{l}{${\rm E}^t_{2}=-t^{-1}e_1+e_2$}\\
&&& 
\multicolumn{2}{l}{${\rm E}^t_{3}=\tfrac{1}{2}t^{-2}e_1-t^{-1}e_2+e_3$} & \multicolumn{2}{l}{${\rm E}^t_{4}=e_4$}\\
\hline
$\PP_{03}^{t^{-1},t^{-1}\alpha,t^{-1}\beta} $&$\to$&$ \PP_{06}^{\alpha,\beta}$ & ${\rm E}^t_{1}=e_1$ & ${\rm E}^t_{2}=e_2$ & ${\rm E}^t_{3}=e_3$ & ${\rm E}^t_{4}=t^{-1}e_4$\\
\hline
$\PP_{03}^{t^{-1},t^{-1}+1,t^{-1}\alpha} $&$\to$&$ \PP_{07}^{\alpha}$ & ${\rm E}^t_{1}=e_1$ & ${\rm E}^t_{2}=-t^{-1}e_1+e_2$ & ${\rm E}^t_{3}=e_3$ & ${\rm E}^t_{4}=t^{-1}e_4$\\
\hline
$\PP_{03}^{0,t,t^{-1}} $&$\to$&$ \PP_{08}$ & ${\rm E}^t_{1}=e_1$ & ${\rm E}^t_{2}=-t^{-2}e_1+e_2$ & ${\rm E}^t_{3}=e_3$ & ${\rm E}^t_{4}=t^{-1}e_4$\\
\hline
$\PP_{03}^{t^{-1},t^{-1}+t,t^{-1}+2t} $&$\to$&$ \PP_{09}$ & \multicolumn{2}{l}{${\rm E}^t_{1}=e_1$} & \multicolumn{2}{l}{${\rm E}^t_{2}=-t^{-2}e_1+t^{-1}e_2$}\\

&& & \multicolumn{2}{l}{${\rm E}^t_{3}=\tfrac{1}{2}t^{-4}e_1-t^{-3}e_2+t^{-2}e_3$} & \multicolumn{2}{l}{${\rm E}^t_{4}=t^{-4}e_4$}\\
\hline

$\PP_{03}^{0,t,2t} $&$\to$&$ \PP_{10}$ & \multicolumn{2}{l}{${\rm E}^t_{1}=e_1$} & \multicolumn{2}{l}{${\rm E}^t_{2}=-t^{-2}e_1+t^{-1}e_2$}\\
&& & \multicolumn{2}{l}{${\rm E}^t_{3}=\tfrac{1}{2}t^{-4}e_1-t^{-3}e_2+t^{-2}e_3$} & \multicolumn{2}{l}{${\rm E}^t_{4}=t^{-4}e_4$}\\
\hline

$\PP_{11}^{t^{-2}\alpha,t^{-1}} $&$\to$&$ \PP_{12}^{\alpha}$ & ${\rm E}^t_{1}=e_1$ & ${\rm E}^t_{2}=t^{-1}e_2$ & ${\rm E}^t_{3}=t^{-1}e_3$ & ${\rm E}^t_{4}=t^{-3}e_4$\\
\hline

$\PP_{11}^{t^{-2},0} $&$\to$&$ \PP_{13}$ & ${\rm E}^t_{1}=e_1$ & ${\rm E}^t_{2}=t^{-1}e_2$ & ${\rm E}^t_{3}=t^{-1}e_3$ & ${\rm E}^t_{4}=t^{-3}e_4$\\
\hline

$\PP_{11}^{0,0} $&$\to$&$ \PP_{14}$ & ${\rm E}^t_{1}=e_1$ & ${\rm E}^t_{2}=t^{-1}e_2$ & ${\rm E}^t_{3}=t^{-1}e_3$ & ${\rm E}^t_{4}=t^{-3}e_4$\\
\hline

$\PP_{11}^{-\alpha\beta,\beta-\alpha} $&$\to$&$ \PP_{15}^{\alpha,\beta}$ & ${\rm E}^t_{1}=e_1+\alpha e_2$ & ${\rm E}^t_{2}=t e_2$ & ${\rm E}^t_{3}=t e_3$ & ${\rm E}^t_{4}=t^2e_4$\\
\hline

$\PP_{11}^{-t^{-2}\alpha,t^{-1}(1-\alpha)} $&$\to$&$ \PP_{16}^{\alpha}$ & ${\rm E}^t_{1}=e_1+t^{-1}\alpha e_2$ & ${\rm E}^t_{2}=e_2$ & ${\rm E}^t_{3}=e_3$ & ${\rm E}^t_{4}=t^{-1}e_4$\\
\hline

$\PP_{11}^{0,-t^{-1}} $&$\to$&$ \PP_{17}$ & ${\rm E}^t_{1}=e_1+t^{-1}e_2$ & ${\rm E}^t_{2}=e_2$ & ${\rm E}^t_{3}=e_3$ & ${\rm E}^t_{4}=t^{-1}e_4$\\
\hline

$\PP_{11}^{\alpha^2+t,-2\alpha} $&$\to$&$ \PP_{18}^{\alpha}$ & ${\rm E}^t_{1}=e_1+\alpha e_2$ & ${\rm E}^t_{2}=t e_2$ & ${\rm E}^t_{3}=t e_3$ & ${\rm E}^t_{4}=t^2e_4$\\
\hline

$\PP_{11}^{t^{-2}+t^{-1},-2t^{-1}} $&$\to$&$ \PP_{19}$ & ${\rm E}^t_{1}=e_1+t^{-1}e_2$ & ${\rm E}^t_{2}=e_2$ & ${\rm E}^t_{3}=e_3$ & ${\rm E}^t_{4}=t^{-1}e_4$\\
\hline

$\PP_{11}^{-\alpha,\alpha-1} $&$\to$&$ \PP_{20}^{\alpha}$ & \multicolumn{2}{l}{${\rm E}^t_{1}=e_1-\alpha e_2+e_3+(1+\alpha)e_4$} & \multicolumn{2}{l}{${\rm E}^t_{2}=-te_2$}\\
&& & \multicolumn{2}{l}{${\rm E}^t_{3}=-te_3-t(1+\alpha)e_4$} & \multicolumn{2}{l}{${\rm E}^t_{4}=-t^2e_4$}\\
\hline

$\PP_{11}^{0,-t^{-1}} $&$\to$&$ \PP_{21}$ & \multicolumn{2}{l}{${\rm E}^t_{1}=e_1+t^{-1}e_2-t^{-1}e_3+(t^{-2}-t^{-3})e_4$} & \multicolumn{2}{l}{${\rm E}^t_{2}=e_2$}\\
&& & \multicolumn{2}{l}{${\rm E}^t_{3}=e_3+(t^{-2}-t^{-1})e_4$} & \multicolumn{2}{l}{${\rm E}^t_{4}=t^{-1}e_4$}\\
\hline

$\PP_{11}^{1+t,-2} $&$\to$&$\PP_{22}$ & ${\rm E}^t_{1}=e_1+e_2-e_3$ & ${\rm E}^t_{2}=t e_2$ & ${\rm E}^t_{3}=t e_3$ & ${\rm E}^t_{4}=t^2e_4$\\
\hline

$\PP_{11}^{t^{-1},0} $&$\to$&$ \PP_{23}$ & ${\rm E}^t_{1}=e_1$ & ${\rm E}^t_{2}=e_2$ & ${\rm E}^t_{3}=e_3$ & ${\rm E}^t_{4}=t^{-1}e_4$\\
\hline
$\PP_{11}^{t^{-1},0} $&$\to$&$ \PP_{24}$ & 
\multicolumn{2}{l}{${\rm E}^t_{1}=e_1-t^{-1}e_3+t^{-2}e_4$} & \multicolumn{2}{l}{${\rm E}^t_{2}=e_2$}\\
&& & \multicolumn{2}{l}{${\rm E}^t_{3}=e_3-t^{-1}e_4$} & \multicolumn{2}{l}{${\rm E}^t_{4}=t^{-1}e_4$}\\
\end{longtable}
}

\medskip
\noindent{\bf Non-degenerations.}
The non-degenerations are following from  
$\dim\mathcal C_1=14>13=\dim\mathcal C_2$, and  

{
\begin{longtable}{c@{\hspace{0.8em}}|@{\hspace{0.8em}}l}
\hline
\endfirsthead
\hline
\endhead
\hline
\endfoot 
\hline
$\PP_{11}^{\alpha,\beta}\not\to\PP_{03}^{\alpha,\beta,\gamma}$ &
\begin{tabular}{@{}l@{}}
$\mathcal R=\big\{{\rm P}\ \big|\ b_{ijk}^l=0\ \text{for all}\ i,j,k,l\big\}$;\\[2pt]
$\PP_{11}^{\alpha,\beta}\in\mathcal R$,\\[2pt]
but $\PP_{03}^{\alpha,\beta,\gamma}\notin\mathcal R$: $[e_1,e_2,e_3]=e_4\neq0$
\end{tabular}\\
\end{longtable}
}

Finally, there are no rigid algebras, since both components are closures of families of orbits of
dimension smaller than the dimension of the component.
\hfill$\square$


\newpage 
\begin{thebibliography}{99}

 


\bibitem{aae23}
Abdurasulov K., Adashev J., Eshmeteva S.,
Transposed Poisson structures on solvable Lie algebras with filiform nilradical,
Communications in Mathematics, 32 (2024), 3, 441--483.
\doi{10.46298/cm.12844}

\bibitem{kz}
Abdurasulov K., Khudoyberdiyev A., Toshtemirova F.,
The geometric classification of nilpotent Lie--Yamaguti, Bol and compatible Lie algebras,
Communications in Mathematics, 33 (2025), 3, 10.
\doi{10.46298/cm.15810}

 

\bibitem{BL08}
Bagger J., Lambert N.,
Gauge symmetry and supersymmetry of multiple M2-branes,
Physical Review D, 77 (2008), 6, 065008.
\doi{10.1103/PhysRevD.77.065008},
\arxiv{0711.0955}

\bibitem{BGN10}
Bai C., Guo L., Ni X.,
Nonabelian generalized Lax pairs, the classical Yang--Baxter equation and post-Lie algebras,
Communications in Mathematical Physics, 297 (2010), 2, 553--596.
\doi{10.1007/s00220-010-0998-7},
\arxiv{0910.3262}

\bibitem{BGS19}
Bai C., Guo L., Sheng Y.,
Bialgebras, the classical Yang--Baxter equation and Manin triples for $3$-Lie algebras,
Advances in Theoretical and Mathematical Physics, 23 (2019), 1, 27--74.
\doi{10.4310/ATMP.2019.v23.n1.a2}

\bibitem{BGLW13}
Bai R., Guo L., Li J., Wu Y.,
Rota--Baxter $3$-Lie algebras,
Journal of Mathematical Physics, 54 (2013), 6.
\doi{10.1063/1.4808053}

\bibitem{BSZ11}
Bai R., Song G., Zhang Y.,
On classification of $n$-Lie algebras,
Frontiers of Mathematics in China, 6 (2011), 4, 581--606.
\doi{10.1007/s11464-011-0107-z}

\bibitem{B60}
Baxter G.,
An analytic problem whose solution follows from a simple algebraic identity,
Pacific Journal of Mathematics, 10 (1960), 3, 731--742.
\doi{10.2140/pjm.1960.10.731}

\bibitem{ben}
Ben Hassine A., Chtioui T., Elhamdadi M., Mabrouk S.,
Cohomology and deformations of left-symmetric Rinehart algebras,
Communications in Mathematics, 32 (2024), 2, 127--152.
\doi{10.46298/cm.12656}

\bibitem{BD16}
Burde D., Dekimpe K.,
Post-Lie algebra structures on pairs of Lie algebras,
Journal of Algebra, 464 (2016), 226--245.
\doi{10.1016/j.jalgebra.2016.05.026}

\bibitem{BC99}
Burde D., Steinhoff C.,
Classification of orbit closures of $4$-dimensional complex Lie algebras,
Journal of Algebra, 214 (1999), 2, 729--739.
\doi{10.1006/jabr.1998.7714}

\bibitem{BLS26}
Busnot Laurent A., Li Y., Sheng Y.,
Post-Hopf algebroids, post-Lie--Rinehart algebras and geometric numerical integration,
Forum of Mathematics, Sigma, 14 (2026), Paper No. e119, 27 pp. \doi{10.1017/fms.2026.10263}

\bibitem{AI10}
de Azc\'arraga J.A., Izquierdo J.M.,
$n$-ary algebras: a review with applications,
Journal of Physics A: Mathematical and Theoretical, 43 (2010), 29, 293001.
\doi{10.1088/1751-8113/43/29/293001},
\arxiv{1005.1028}


\bibitem{ACK19}
Deré J.,   Origlia M.,   
On post-Lie algebra structures coming from simply transitive NIL-affine actions, Transformation Groups, 31 (2026),  2, 1391--1415.
\doi{10.1007/s00031-025-09906-2}


\bibitem{EMM17}
Ebrahimi-Fard K., Mencattini I., Munthe-Kaas H.,
Post-Lie algebras and factorization theorems,
Journal of Geometry and Physics, 119 (2017), 19--33.
\doi{10.1016/j.geomphys.2017.04.007}

\bibitem{FKS}
Fehlberg J\'unior R., Kaygorodov I., Saydaliyev A.,
The geometric classification of symmetric Leibniz algebras,
Communications in Mathematics, 33 (2025), 1, 10.
\doi{10.46298/cm.15949}

\bibitem{FKS25}
Fehlberg J\'unior R., Kaygorodov I., Saydaliyev A.,
The complete classification of irreducible components of varieties of Jordan superalgebras,
Communications in Mathematics, 33 (2025), 3, 15.
\doi{10.46298/cm.16917}

\bibitem{F85}
Filippov V.,
$n$-Lie algebras,
Siberian Mathematical Journal, 26 (1985), 6, 879--891.
\doi{10.1007/BF00969110}

\bibitem{Fl68}
Flanigan F.J.,
Algebraic geography: varieties of structure constants,
Pacific Journal of Mathematics, 27 (1968), 1, 71--79.
\doi{10.2140/pjm.1968.27.71}

\bibitem{G64}
Gerstenhaber M.,
On the deformation of rings and algebras,
Annals of Mathematics, 79 (1964), 1, 59--103.
\doi{10.2307/1970484}

 

\bibitem{bb}
Gilliers N.,   
Post-Hopf algebras and non-commutative probability theory, 
Journal of Algebra, 671 (2025), 1--60.
\doi{10.1016/j.jalgebra.2025.02.012}

\bibitem{GRH}
Grunewald F., O'Halloran J.,
Varieties of nilpotent Lie algebras of dimension less than six,
Journal of Algebra, 112 (1988), 2, 315--325.
\doi{10.1016/0021-8693(88)90093-2}

\bibitem{GRH3}
Grunewald F., O'Halloran J.,
Deformations of Lie algebras,
Journal of Algebra, 162 (1993), 1, 210--224.
\doi{10.1006/jabr.1993.1250}

\bibitem{HSZ23}
Hou S., Sheng Y., Zhou Y.,
$3$-post-Lie algebras and relative Rota--Baxter operators of nonzero weight on $3$-Lie algebras,
Journal of Algebra, 615 (2023), 103--129.
\doi{10.1016/j.jalgebra.2022.10.016}

\bibitem{k23}
Kaygorodov I.,
Non-associative algebraic structures: classification and structure,
Communications in Mathematics, 32 (2024), 3, 1--62.
\doi{10.46298/cm.11419}

\bibitem{MS}
Kaygorodov I., Khrypchenko M., P\'aez-Guill\'an P.,
The geometric classification of non-associative algebras: a survey,
Communications in Mathematics, 32 (2024), 2, 185--284.
\doi{10.46298/cm.14458}

\bibitem{KV19}
Kaygorodov I., Volkov Yu.,
The variety of $2$-dimensional algebras over an algebraically closed field,
Canadian Journal of Mathematics, 71 (2019), 4, 819--842.
\doi{10.4153/S0008414X18000056}

\bibitem{KV20}
Kaygorodov I., Volkov Yu.,
Degenerations of Filippov algebras,
Journal of Mathematical Physics, 61 (2020), 2, 021701.
\doi{10.1063/1.5119393}

\bibitem{cc}
Li Y.,   Sheng Y.,   Tang R.,  
Post-Hopf algebras, relative Rota-Baxter operators and solutions to the Yang-Baxter equation, 
Journal of Noncommutative Geometry, 18 (2024),  2, 605--630. 
\doi{10.4171/JNCG/537}

\bibitem{l24}
Lopes S.,
Noncommutative algebra and representation theory: symmetry, structure \& invariants,
Communications in Mathematics, 32 (2024), 3, 63--117.
\doi{10.46298/cm.11678}

\bibitem{MKL13}
Munthe-Kaas H., Lundervold A.,
On post-Lie algebras, Lie--Butcher series and moving frames,
Foundations of Computational Mathematics, 13 (2013), 4, 583--613.
\doi{10.1007/s10208-013-9167-7},
\arxiv{1203.4738}

\bibitem{Maz80}
Mazzola G.,
Generic finite schemes and Hochschild cocycles,
Commentarii Mathematici Helvetici, 55 (1980), 1, 267--293.
\doi{10.1007/BF02566686}

\bibitem{N73}
Nambu Y.,
Generalized Hamiltonian dynamics,
Physical Review D, 7 (1973), 8, 2405--2412.
\doi{10.1103/PhysRevD.7.2405}

\bibitem{NR66}
Nijenhuis A., Richardson R.W.,
Cohomology and deformations in graded Lie algebras,
Bulletin of the American Mathematical Society, 72 (1966), 1, 1--29.
\doi{10.1090/S0002-9904-1966-11401-5}

\bibitem{kms}
Sartayev B.,
Some generalizations of the variety of transposed Poisson algebras,
Communications in Mathematics, 32 (2024), 2, 55--62.
\doi{10.46298/cm.11346}


\bibitem{aa}
Sciandra A.,   
Yetter-Drinfeld post-Hopf algebras and Yetter-Drinfeld relative Rota-Baxter operators, 
Journal of Noncommutative Geometry, 20 (2026), 3, 995--1028.
\doi{10.4171/JNCG/621}


\bibitem{SS78}
Skjelbred T., Sund T.,
Sur la classification des alg\`ebres de Lie nilpotentes,
Comptes Rendus de l'Acad\'emie des Sciences Paris, S\'erie A-B, 286 (1978), 5, A241--A242.

\bibitem{T94}
Takhtajan L.,
On foundation of the generalized Nambu mechanics,
Communications in Mathematical Physics, 160 (1994), 2, 295--315.
\doi{10.1007/BF02103278},
\arxiv{hep-th/9301111}

\bibitem{V07}
Vallette B.,
Homology of generalized partition posets,
Journal of Pure and Applied Algebra, 208 (2007), 2, 699--725.
\doi{10.1016/j.jpaa.2006.03.012},
\arxiv{math/0405312}

\bibitem{V08}
Vallette B.,
Manin products, Koszul duality, Loday algebras and Deligne conjecture,
Journal f\"ur die reine und angewandte Mathematik, 620 (2008), 105--164.
\doi{10.1515/CRELLE.2008.051},
\arxiv{math/0609002}

\end{thebibliography}
\end{document}